\documentclass[11pt]{article}

\usepackage[T1]{fontenc}
\usepackage[utf8]{inputenc}
\usepackage{lmodern}
\usepackage{amsmath,amssymb,amsthm,mathtools}
\usepackage{enumitem}
\usepackage{microtype}
\usepackage{xcolor}
\usepackage[a4paper,margin=30mm]{geometry}
\usepackage[colorlinks=true,linkcolor=blue!55!black,citecolor=blue!55!black,
urlcolor=blue!55!black]{hyperref}

\newtheorem{theorem}{Theorem}[section]
\newtheorem{proposition}[theorem]{Proposition}
\newtheorem{lemma}[theorem]{Lemma}
\newtheorem{corollary}[theorem]{Corollary}
\theoremstyle{definition}
\newtheorem{definition}[theorem]{Definition}
\newtheorem{remark}[theorem]{Remark}

\newcommand{\R}{\mathbb{R}}
\newcommand{\C}{\mathbb{C}}
\newcommand{\cD}{\mathcal{D}}
\newcommand{\cH}{\mathcal{H}}
\newcommand{\cK}{\mathcal{K}}
\newcommand{\cP}{\mathcal{P}}
\newcommand{\cV}{\mathcal{V}}
\newcommand{\cX}{\mathcal{X}}
\newcommand{\cY}{\mathcal{Y}}
\newcommand{\cZ}{\mathcal{Z}}
\newcommand{\cA}{\mathcal{A}}
\newcommand{\lip}{\operatorname{lip}}
\newcommand{\slope}{\operatorname{slope}}
\newcommand{\norm}[1]{\left\lVert #1\right\rVert}

\title{Slowly Oscillating Periodic Solutions in a Queueing-Delay System}
\author{István Balázs\thanks{HUN-REN-SZTE Analysis and Application Research Group, Bolyai Institute, University of Szeged, Hungary}}
\date{}

\begin{document}

\maketitle

\begin{abstract}
We study a rate control system in which the waiting time reported
by a finite queue plays two roles.  It enters the rate equation
directly and determines the past instant at which the queue length
is sampled.  The queue is reflected at both boundaries.  At an
equilibrium with a partially filled queue, linearization yields a
cyclic system for the rate and the waiting time.  We derive all
imaginary-root thresholds and give explicit spectral and gain
inequalities ensuring the existence of a nonconstant slowly
oscillating periodic solution.  Along this solution
each excursion above or below the service capacity lasts longer than
the lag at the end of the excursion.

The proof rests on a uniform bound on the time to the second crossing
of capacity for all nonequilibrium states on the return section.
A Riccati comparison rules out trajectories that stay on one side of
capacity.  Near equilibrium we rescale the solutions
and use Laplace residues to show that every nonzero limiting direction
of the section has an unstable oscillatory component.  This gives the
uniform bound needed to apply Browder's fixed-point theorem to the
return map.  We exhibit an affine example in the resulting open
parameter region and show that existence persists under small
equilibrium-preserving \(C^2\) perturbations of the feedback laws.
\end{abstract}



\section{Introduction}

A packet's waiting time tells the sender how much work was in the
queue when the packet arrived.  By the time the sender receives the
acknowledgement, the queue may have grown or even emptied.  The longer
the wait, the older the information on which the sender bases the
next rate adjustment.  We ask whether this feedback can sustain
periodic oscillations about the service capacity, with each excursion
above or below capacity lasting longer than the total lag measured
at its end.

The motivation for system~\eqref{eq:x}--\eqref{eq:z} comes from the
congestion control scheme of Alpcan and Ba{\c{s}}ar
\cite{AlpcanBasar2003}.  In their model a user derives utility from
transmitting data and pays a price per unit of rate proportional to the
queueing delay along the route.  Within the admissible rate interval,
the user increases the rate when the marginal utility exceeds this price
and decreases it when the price exceeds the marginal utility.  We
consider a single queue and allow the response to the reported waiting
time to be nonlinear.  Our main result, Theorem~\ref{thm:unconditional},
gives sufficient conditions for the existence of a slowly oscillating
periodic solution of this system.

To describe how the waiting time reported to the sender depends on
the past, we use the queue equations of Bal\'azs and Krisztin
\cite{BalazsKrisztin2020}.  As in their study of periodic solutions,
we take the forward transmission time to be zero and scale the fixed
part of the remaining delay to one.  In both models the waiting time
\(z(t)\) reported at time \(t\) is determined by the length of the
queue at time \(t-z(t)-1\).

The difference lies in how the sender uses this information.
In the system studied by Bal\'azs and Krisztin
\cite[eqs.~(1.8)--(1.10) and Section~4]{BalazsKrisztin2020}, the delay
selects a past rate, and the feedback function acts on
\(x(t-z(t)-1)-x_*\), the deviation of that rate from equilibrium.
In \eqref{eq:x} the feedback function acts on the waiting time
\(z(t)\) itself.  To see the effect of this distinction, consider a
constant rate history.  A change in the reported waiting time moves
the sampling point along that history without changing the sampled
rate.  It therefore leaves the rate derivative unchanged in the earlier
model, whereas in \eqref{eq:x} it can change that derivative.

The location of the equilibrium also matters.  Bal\'azs and Krisztin
study oscillations about a rate \(x_*<c\).  At this rate a nonempty
queue drains and an empty queue stays empty.  In our setting the
equilibrium rate equals capacity and the queue is partially filled.
Even a small excess or deficit of input changes the amount of work
in the queue.  The resulting change in waiting time in turn affects
the rate.  This coupling persists in the linearization, which explains
why the scalar delay equation used to prove ejectivity in
\cite{BalazsKrisztin2020} gives way here to a cyclic system for the rate
and the waiting time.

Since the observation time moves with the solution, the regularity of
the solution operators depends on the choice of phase space.  This
issue is central to the theory of state-dependent delay equations.
Walther \cite{Walther2003} developed the solution-manifold approach to
differentiable semiflows, and Hartung, Krisztin, Walther, and Wu
\cite{HartungEtAl2006} survey existence, smoothness, linearization, and
applications.  For periodic solutions, local and global Hopf bifurcation
results are due to Eichmann \cite{Eichmann2006} and Hu and Wu
\cite{HuWu2010}, respectively.

Our approach follows a line of work on periodic solutions under
negative feedback that uses return maps and ejective fixed points
\cite{Nussbaum1974}.  Kuang and Smith \cite{KuangSmith1992} studied
slowly oscillating periodic solutions of autonomous equations with
state-dependent delay.  Magal and Arino \cite{MagalArino2000} and
Mallet-Paret, Nussbaum, and Paraskevopoulos \cite{MalletParetEtAl1994}
treated more general periodic-solution problems with state-dependent
delays.  For cyclic feedback systems with constant delay, Ivanov and
Lani-Wayda \cite{IvanovLaniWayda2020} combined an unstable-manifold
construction with a fixed-point argument.  In the cyclic system
considered here, the choice of return section depends on the order in
which changes in the rate and the waiting time affect one another.

One way to study this order is to count sign changes along a solution.
Bal\'azs and Garab \cite{BalazsGarab2026} constructed a discrete
Lyapunov functional for this purpose in unidirectional cyclic systems
with time-variable or state-dependent delay.  Their hypotheses include
a strictly increasing delayed-time map with bounded lag.  Their theory
applies along a trajectory that stays in the queue interior, with the
delay viewed as a function of time.  A trajectory starting on our
return section, however, may reach either boundary.  Reflection sets
the queue velocity to zero when it would be negative at an empty queue
or positive at a full queue.  The resulting discontinuity violates the
\(C^1\) assumption on the component vector fields in hypothesis \ref{H1}
of \cite{BalazsGarab2026}.

To allow for reflection we track the crossings of the capacity level
directly, adapting the fixed-point argument of
\cite{BalazsKrisztin2020}.  In Section~\ref{sec:system} we recall how
to reconstruct the queue from a rate history and a single value of
the waiting time.  We then derive the cyclic equations in
Section~\ref{sec:capacity} and identify the interval of gains for
which the linearization has exactly one unstable conjugate pair.

To construct the return map in Section~\ref{sec:return}, we start with
the rate above capacity or just beginning to rise above it.  We follow
the rate through a downward crossing and the next upward crossing.
We then wait until the delayed
argument reaches the upward crossing.  At that instant the part of the history needed
to continue the solution begins precisely at the start of a positive
excursion.  This observation determines both the return time and the
shape of the section.

The construction requires a common upper bound on the time of the
second crossing.  Taking this bound as hypothesis~(R), we show in
Section~\ref{sec:fixed} that the equilibrium is an ejective fixed point
of the return map for gains in the spectral interval found in
Section~\ref{sec:capacity}.  Browder's theorem then gives a second
fixed point and hence a periodic solution.

We prove (R) in Section~\ref{sec:verify} under a further lower bound on
the gain.  A Riccati comparison gives two crossings for each individual
trajectory, and a rescaling argument makes the bound uniform as the
initial state approaches equilibrium.  An affine example shows that
the combined inequalities \eqref{eq:return-parameter-region} hold on a
nonempty open range of gains.  Corollary~\ref{cor:C2-robustness} extends
the existence result to nearby nonlinear \(C^2\) feedback laws that
preserve the equilibrium.

\section{The system and its semiflow}\label{sec:system}

Let \(0<a<c<b\) and \(q>0\).  A server of capacity \(c\) receives data
at rate \(x(t)\in[a,b]\).  Write \(y(t)\) for the amount of work waiting
in a buffer of size \(q\), and \(z(t)\) for the waiting time reported
to the sender at time \(t\).  We consider
\begin{align}
 \dot x(t)&=\widetilde f(x(t))-\widetilde g(z(t)),
 \label{eq:x}\\
 \dot y(t)&=
 \begin{cases}
 x(t)-c, & 0<y(t)<q,\\
 [x(t)-c]^+, & y(t)=0,\\
 -[x(t)-c]^-, & y(t)=q,
 \end{cases}
 \label{eq:y}\\
 z(t)&=\frac1c y\bigl(t-z(t)-1\bigr),
 \label{eq:z}
\end{align}
where \(u^+=\max\{u,0\}\) and \(u^-=\max\{-u,0\}\).

While there is work in the queue and space in the buffer, the queue
grows or shrinks at a rate equal to the difference between input and
service.  The two boundary cases in \eqref{eq:y} prevent the queue
from becoming negative or exceeding the buffer size.  As soon as the
imbalance reverses, the queue leaves the boundary.

To relate this balance to the information available to the sender,
consider a packet acknowledged at time \(t\).  Processing and the
return of the acknowledgement together take one time unit.  Since
the packet also waited \(z(t)\) time units for service, it joined the
queue at time \(t-z(t)-1\).  Dividing the amount of work ahead of it
at that instant by the service capacity gives the waiting time.  This
explains why \(z(t)\) occurs on both sides of \eqref{eq:z} and why a
sender may still receive reports of a positive waiting time after the
queue has emptied.

It is this reported waiting time that enters the rate equation.
In the interior of the rate interval, Alpcan and Ba{\c{s}}ar
\cite[eqs.~(3)--(6)]{AlpcanBasar2003} use the difference between the
marginal utility \(U_i'(x_i)\) and the congestion price \(\alpha_i D_i\).
The corresponding terms in \eqref{eq:x} are \(\widetilde f(x(t))\)
and \(\widetilde g(z(t))\), respectively.  Here \(D_i\) denotes the
total queueing delay on user \(i\)'s route.  Alpcan and Ba{\c{s}}ar
use a fixed propagation delay in their single-link stability analysis
\cite[Section~IV-A, eq.~(21)]{AlpcanBasar2003}.  In \eqref{eq:z},
as in \cite[eq.~(1.3)]{BalazsKrisztin2020}, the elapsed time since
the queue was observed includes the waiting time itself.

Although the observation time varies, the buffer size limits how far
back we need to look.  At most \(q\) units of work can be waiting for
service, so the waiting time cannot exceed \(q/c\).  Adding the fixed
time unit gives the maximum history length.  We thus set
\begin{equation}\label{eq:rZ}
 r=1+\frac qc,
 \qquad
 \cZ=\left[0,\frac qc\right].
\end{equation}
If \(u\) is continuous on an interval containing \([t-r,t]\), its history
at time \(t\) is
\[
 u_t(s)=u(t+s),
 \qquad -r\le s\le0.
\]
For a Lipschitz function \(\phi:I\to\R\), write
\begin{align*}
 \lip(\phi)&=\sup_{s,t\in I,\ s\ne t}
 \frac{|\phi(t)-\phi(s)|}{|t-s|},\\
 \slope(\phi)&=\left\{
 \frac{\phi(t)-\phi(s)}{t-s}:s,t\in I,\ s\ne t\right\}.
\end{align*}
We use the uniform norm on history spaces and the product norm
\begin{equation}\label{eq:product-norm}
 \norm{(\phi,\zeta)}
 =\norm{\phi}_{[-r,0]}+|\zeta|.
\end{equation}
For \(K>0\), let
\begin{align*}
 \cX_K={}&\left\{\phi\in C([-r,0],\R):
 \phi([-r,0])\subset[a,b],\ \lip(\phi)\le K\right\},\\
 \cY={}&\left\{\psi\in C([-r,0],\R):
 \psi([-r,0])\subset[0,q],\
 \slope(\psi)\subset[a-c,b-c]\right\}.
\end{align*}

The initial data consist of a rate history \(\phi\) and the waiting
time \(\zeta\) reported at time zero.  This waiting time fixes the
queue length at time \(-\zeta-1\) through \eqref{eq:z}.  From that
instant the known input \(\phi\) determines the queue up to time zero.
We call \([-\zeta-1,0]\) the \emph{active history interval}.

For \((\phi,\zeta)\in\cX_K\times\cZ\), write
\(\gamma(\phi,\zeta)=\psi\in\cY\) for the compatible queue history.
On the earlier part of the history we use the constant extension
\begin{equation}\label{eq:gamma-characterization}
 \psi(s)=c\zeta\quad(-r\le s\le-\zeta-1),
\end{equation}
and on \([-\zeta-1,0]\) we take the unique reflected-queue solution
driven by \(x(s)=\phi(s)\) and starting from
\(\psi(-\zeta-1)=c\zeta\).  This is the reconstruction map of
\cite[Proposition~3.6]{BalazsKrisztin2020}.  The constant extension
allows us to work on a common interval for all initial delays.
Proposition~\ref{prop:centered-system} will show that subsequent
observations never refer to a time before \(-\zeta-1\).

\begin{definition}[Solution]\label{def:solution}
Let \(T>0\).  A solution of \eqref{eq:x}--\eqref{eq:z} on \([0,T]\) with
initial state \((\phi,\zeta)\in\cX_K\times\cZ\) is a triple \((x,y,z)\)
such that:
\begin{enumerate}[label=\textup{(\roman*)}]
	\item \(x:[-r,T]\to[a,b]\) is continuous, differentiable on \((0,T]\),
	\(x_0=\phi\), and \eqref{eq:x} holds on \((0,T]\);
	\item \(y:[-r,T]\to[0,q]\) is continuous and locally absolutely
	continuous on \([-\zeta-1,T]\), its initial history is
	\(y_0=\gamma(\phi,\zeta)\), and \eqref{eq:y} holds almost everywhere
	on \([-\zeta-1,T]\);
	\item \(z:[0,T]\to\cZ\) is continuous, \(z(0)=\zeta\), and
	\eqref{eq:z} holds for every \(t\in[0,T]\).
\end{enumerate}
The boundary equations in \eqref{eq:y} are understood in this almost
everywhere sense.
\end{definition}

For the solution to remain in the phase space, the rate must stay in
its prescribed interval and its derivative must respect the Lipschitz
bound on admissible histories.  To ensure these properties and control
the dependence on the initial state, we assume that
\begin{enumerate}[label=(W\arabic*)]
	\item \label{W1} \(\widetilde f:[a,b]\to\R\) and
	\(\widetilde g:\cZ\to\R\) are Lipschitz continuous;
	\item \label{W2}
	\[
	K\ge
	\max_{\substack{\xi\in[a,b]\\ \zeta\in\cZ}}
	\left|\widetilde f(\xi)-\widetilde g(\zeta)\right|;
	\]
	\item \label{W3} for every \(\zeta\in\cZ\),
	\[
	\widetilde f(a)-\widetilde g(\zeta)>0,
	\qquad
	\widetilde f(b)-\widetilde g(\zeta)<0.
	\]
\end{enumerate}

\begin{theorem}[Continuous semiflow]\label{thm:semiflow}
Assume \ref{W1}--\ref{W3}.  For every
\((\phi,\zeta)\in\cX_K\times\cZ\), system
\eqref{eq:x}--\eqref{eq:z} has a unique global solution in the phase-space
sense of \cite[Theorem~3.10]{BalazsKrisztin2020}.  Its solution operators
define a continuous semiflow
\[
 \Theta:[0,\infty)\times\cX_K\times\cZ
 \longrightarrow\cX_K\times\cZ,
 \qquad
 \Theta(t,\phi,\zeta)
 =\bigl(x_t^{\phi,\zeta},z^{\phi,\zeta}(t)\bigr).
\]
More precisely, there are constants \(M\ge1\) and \(L>0\), independent of
the initial states, such that
\begin{equation}\label{eq:semiflow-Lipschitz}
 \norm{\Theta(t,\phi_1,\zeta_1)-\Theta(t,\phi_2,\zeta_2)}
 \le M e^{(1+L)t}
 \norm{(\phi_1,\zeta_1)-(\phi_2,\zeta_2)}
\end{equation}
for all \(t\ge0\).  The constants depend only on the fixed phase-space
bounds, the queue parameters, and Lipschitz constants for the feedback and
the reconstruction maps.  In particular, on \([0,T]\) one may take
\(C_T=M e^{(1+L)T}\).
\end{theorem}

\begin{proof}
Define
\[
 G(\phi,\zeta)
 =\widetilde f(\phi(0))-\widetilde g(\zeta).
\]
Then \ref{W1}--\ref{W3} are precisely conditions (G1)--(G3) in
\cite{BalazsKrisztin2020}.  Proposition~3.5 of that article, with
\(r_1=1\), gives the unique Lipschitz map
\(\sigma:\cY\to\cZ\) satisfying
\[
 \sigma(\psi)=\frac1c\psi\bigl(-\sigma(\psi)-1\bigr).
\]
The queue history compatible with a given pair \((\phi,\zeta)\) is
recovered by the map \(\gamma\) of
\cite[Proposition~3.6]{BalazsKrisztin2020}.  The conclusion, including
\eqref{eq:semiflow-Lipschitz}, is therefore a direct application of
\cite[Theorem~3.10 and estimate~(3.15)]{BalazsKrisztin2020}.
\end{proof}

The general semiflow theorem of \cite{BalazsKrisztin2020} allows the
rate derivative to depend on both the rate history and the current
delay.  This explains why the same well-posedness result covers the
two rate laws.  To study crossings of the equilibrium rate we now
use the particular form of \eqref{eq:x}.

\section{The capacity equilibrium}\label{sec:capacity}

An interior queue is stationary precisely when the input rate balances
the service capacity.  At this rate the queue equation alone leaves the
queue length undetermined.  The rate equation selects the waiting time
at which the two terms in \eqref{eq:x} balance.  Let \(z_*\) satisfy
\begin{equation}\label{eq:equilibrium}
 0<z_*<\frac qc,
 \qquad
 \widetilde f(c)=\widetilde g(z_*),
\end{equation}
and set \(y_*=cz_*\).  Introduce the centered variables
\begin{equation}\label{eq:centered-variables}
 v(t)=x(t)-c,
 \qquad
 w(t)=z(t)-z_*.
\end{equation}
Let
\[
 A=a-c<0,
 \qquad
 B=b-c>0,
 \qquad
 J=\left[-z_*,\frac qc-z_*\right],
\]
and define
\begin{equation}\label{eq:fg}
 f(v)=\widetilde f(c)-\widetilde f(c+v),
 \qquad
 g(w)=\widetilde g(z_*+w)-\widetilde g(z_*).
\end{equation}
Then the rate equation becomes
\begin{equation}\label{eq:v-equation}
 \dot v(t)=-f(v(t))-g(w(t)).
\end{equation}

We impose the following monotonicity and invariance assumptions for
the return-map construction.
\begin{enumerate}[label=(H\arabic*)]
	\item \label{H1} \(f\) and \(g\) are the restrictions of \(C^2\) functions
	defined on open neighborhoods of \([A,B]\) and \(J\), respectively,
	\(f(0)=g(0)=0\), and
	\[
	f'(v)\ge0\quad(v\in[A,B]),
	\qquad
	g'(w)>0\quad(w\in J);
	\]
	\item \label{H2} for every \(w\in J\),
	\[
	-f(A)-g(w)>0,
	\qquad
	-f(B)-g(w)<0.
	\]
\end{enumerate}
Hypothesis~\ref{H2} expresses the inward-pointing condition in the
centered variables.  Under \ref{H1}, the waiting time determines the
direction of a crossing.  Indeed, at a zero of \(v\) the first term
in \eqref{eq:v-equation} vanishes, so a waiting time above \(z_*\)
gives a downward crossing and one below \(z_*\) an upward crossing.

To follow the rate from one crossing to the next, we therefore need
to know how the waiting time evolves.  Differentiating \eqref{eq:z}
involves both the change in queue length and the motion of the time
at which that length is observed.  To express their combined effect
in the interior and at the boundaries, define
\begin{equation}\label{eq:h}
 h(v)=\frac{v}{c+v},
 \qquad v\in[A,B],
\end{equation}
and the reflected function
\begin{equation}\label{eq:calH}
 \cH(v,w)=
 \begin{cases}
 h(v), & -z_*<w<q/c-z_*,\\
 [h(v)]^+, & w=-z_*,\\
 -[h(v)]^-, & w=q/c-z_*.
 \end{cases}
\end{equation}

\begin{proposition}[The centered cyclic system]\label{prop:centered-system}
Let
\[
 \eta(t)=t-z(t)-1=t-z_*-w(t)-1.
\]
Then, almost everywhere,
\begin{equation}\label{eq:w-equation}
 \dot w(t)=\cH\bigl(v(\eta(t)),w(t)\bigr).
\end{equation}
Moreover, \(\eta\) is strictly increasing and
\begin{equation}\label{eq:eta-slopes}
 \frac cb(t-s)\le\eta(t)-\eta(s)\le\frac ca(t-s)
 \qquad(0\le s<t).
\end{equation}
\end{proposition}

\begin{proof}
At times for which \(0<y(\eta(t))<q\), differentiation of
\eqref{eq:z} gives
\[
 \dot z(t)
 =\frac1c\dot y(\eta(t))(1-\dot z(t))
 =\frac1c v(\eta(t))(1-\dot z(t)).
\]
Since \(c+v(\eta(t))=x(\eta(t))>0\), it follows that
\[
 \dot z(t)=\frac{v(\eta(t))}{c+v(\eta(t))}=h(v(\eta(t))).
\]
At the two queue boundaries the same calculation, using the corresponding
one-sided branch in \eqref{eq:y}, gives the second and third cases in
\eqref{eq:calH}.  Finally,
\(\dot\eta=1-\dot z\).  In the interior this equals
\(c/(c+v(\eta))\); the boundary values are obtained by truncating toward
one.  Since \(a\le c+v\le b\), integration yields
\eqref{eq:eta-slopes}.
\end{proof}

From this point on, a \emph{solution of the centered system} means the pair
\((v,w)=(x-c,z-z_*)\) obtained from a solution of
\eqref{eq:x}--\eqref{eq:z}.  It satisfies
\eqref{eq:v-equation} and \eqref{eq:w-equation}, with
\(\eta(t)=t-z_*-w(t)-1\).

By the lower bound in \eqref{eq:eta-slopes}, successive observations
sample the rate history in chronological order.  As long as the queue
is in the interior at the sampled time, a rate above capacity increases
\(w\) and a rate below capacity decreases it.  Reflection can halt
this change at a boundary without reversing its direction.  The change
in waiting time in turn affects the rate through \eqref{eq:v-equation}.

To see how this feedback acts near the capacity equilibrium, set
\begin{equation}\label{eq:linear-coefficients}
 \mu=f'(0)=-\widetilde f'(c),
 \qquad
 \nu=g'(0)=\widetilde g'(z_*),
 \qquad
 r_*=1+z_*.
\end{equation}
Since \(z_*\) lies in the interior of the delay interval, reflection
is inactive near equilibrium.  The coefficients \(\mu\) and \(\nu\)
measure the responses to the current rate and the reported waiting
time, respectively, and \(r_*\) is the total lag at equilibrium.
Moving the evaluation point along the constant equilibrium rate
history makes no first-order contribution.  The variation of the
waiting time itself still enters \eqref{eq:v-equation}, so the
linearization at \((v,w)=(0,0)\) is
\begin{equation}\label{eq:linearized-system}
 \dot V(t)=-\mu V(t)-\nu W(t),
 \qquad
 \dot W(t)=\frac1c V(t-r_*).
\end{equation}
A \emph{solution of the linearized system} means a pair \((V,W)\)
satisfying \eqref{eq:linearized-system}.
Substitution of exponential solutions in the two equations gives
the characteristic equation
\begin{equation}\label{eq:characteristic}
 \lambda(\lambda+\mu)+\frac\nu c e^{-\lambda r_*}=0.
\end{equation}

The factor \(\lambda\) multiplying \(\lambda+\mu\) in
\eqref{eq:characteristic} comes from the equation for \(W\).  In
the empty-queue problem of \cite[Section~4]{BalazsKrisztin2020},
the equilibrium rate lies strictly below capacity.  As long as the
rate stays close enough to that value, an empty queue stays empty.
With an empty queue history the lag is one and the earlier rate law
reduces to a scalar delay equation.  Here both components enter the
spectral calculation.

We vary the gain \(\nu/c\) while keeping \(\mu\) and \(r_*\) fixed.
The first two crossings of the imaginary axis delimit the range in
which precisely one oscillatory mode grows.  We use this mode twice,
first to prove ejectivity and later to bound the time between returns
near equilibrium.

\begin{theorem}[Spectral thresholds]\label{thm:spectral}
Assume \(\mu>0\), and write \(k=\nu/c\).  For every integer \(n\ge0\),
there is a unique number
\[
 \omega_n\in\left(\frac{2n\pi}{r_*},
 \frac{2n\pi+\pi/2}{r_*}\right)
\]
satisfying
\begin{equation}\label{eq:omega-n}
 \omega_n r_*
 =\arctan\left(\frac\mu{\omega_n}\right)+2n\pi.
\end{equation}
Define
\begin{equation}\label{eq:k-n}
 k_n=\omega_n\sqrt{\omega_n^2+\mu^2}.
\end{equation}
Then:
\begin{enumerate}[label=\textup{(\roman*)}]
	\item \eqref{eq:characteristic} has imaginary roots if and only if
	\(k=k_n\) for some \(n\ge0\); at that value the roots are
	\(\lambda=\pm i\omega_n\);
	\item these roots are simple and cross from left to right as \(k\)
	increases;
	\item all characteristic roots have negative real part for
	\(0<k<k_0\), whereas for \(k_0<k<k_1\) exactly one conjugate pair
	lies in the open right half-plane.
\end{enumerate}
In particular, \(k_0<\nu/c<k_1\) is an explicit open parameter region in
which the dominant characteristic pair is unstable.
\end{theorem}

\begin{proof}
Substitution of \(\lambda=i\omega\), \(\omega>0\), into
\eqref{eq:characteristic} gives
\begin{equation}\label{eq:imaginary-equations}
 k\cos(\omega r_*)=\omega^2,
 \qquad
 k\sin(\omega r_*)=\mu\omega.
\end{equation}
Both right-hand sides are positive.  Hence
\(\omega r_*\in(2n\pi,2n\pi+\pi/2)\) for some \(n\ge0\), and division of
the equations yields \eqref{eq:omega-n}.  As \(\omega\downarrow0\), the
left-hand side of \eqref{eq:omega-n} tends to \(0\), whereas the right-hand
side tends to \(2n\pi+\pi/2\).  As \(\omega\to\infty\), the left-hand side
tends to \(\infty\), whereas the right-hand side tends to \(2n\pi\).
Moreover, the left-hand side is strictly increasing in \(\omega\), while the
right-hand side is strictly decreasing.  The intermediate value theorem
therefore gives a unique positive solution.  At the lower endpoint
\(\omega=2n\pi/r_*\), interpreted by the limit \(\omega\downarrow0\) when
\(n=0\), the left-hand side is no larger than the right-hand side.  At the
upper endpoint \(\omega=(2n\pi+\pi/2)/r_*\), it is strictly larger.  Thus the
solution lies in the interval asserted in the theorem.  Squaring and adding
\eqref{eq:imaginary-equations} gives \eqref{eq:k-n}.  Since
\(\omega_n<\omega_{n+1}\), the sequence \((k_n)\) is strictly increasing.

Let
\[
 \Delta(\lambda,k)=\lambda(\lambda+\mu)+ke^{-\lambda r_*}.
\]
Implicitly differentiating the equation
\(\Delta(\lambda(k),k)=0\) with respect to \(k\), and then evaluating at
\((\lambda,k)=(i\omega_n,k_n)\), gives
\[
 \frac{d\lambda}{dk}
 =-\frac{e^{-\lambda r_*}}
 {2\lambda+\mu-k r_*e^{-\lambda r_*}}.
\]
Using \eqref{eq:imaginary-equations}, one obtains
\begin{equation}\label{eq:crossing-direction}
 \left.\Re\frac{d\lambda}{dk}\right|_{(i\omega_n,k_n)}
 =\frac{\omega_n^2
 \bigl[\mu+r_*(\omega_n^2+\mu^2)\bigr]}
 {k_n\bigl[(\mu-r_*\omega_n^2)^2
 +\omega_n^2(2+r_*\mu)^2\bigr]}>0.
\end{equation}
The denominator in the implicit derivative is nonzero because its imaginary
part is \(\omega_n(2+r_*\mu)>0\); thus the roots are simple.

There are no roots in the closed right half-plane for all sufficiently
small \(k>0\).  Indeed, if \(\Re\lambda\ge0\), then
\[
 |\lambda|\mu
 \le|\lambda|\,|\lambda+\mu|
 =k e^{-r_*\Re\lambda}
 \le k,
\]
so \(|\lambda|\le k/\mu\).  If a sequence \(k_j\downarrow0\) as
\(j\to\infty\) admitted
roots \(\lambda_j\) with nonnegative real part, division of
\(\Delta(\lambda_j,k_j)=0\) by \(k_j\) and passage to a subsequence would
give
\[
 \mu\lim_{j\to\infty}\frac{\lambda_j}{k_j}+1=0,
\]
which puts \(\lambda_j\) in the open left half-plane for large \(j\), a
contradiction.

We give the root-count step explicitly.  Fix a compact parameter interval
\(I=[\kappa,K]\subset(0,\infty)\).  If
\(\Delta(\lambda,k)=0\) and \(\Re\lambda\ge0\), then
\[
 |\lambda|^2\le |\lambda|\,|\lambda+\mu|
 =k e^{-r_*\Re\lambda}\le K.
\]
Choose once and for all \(R>\sqrt K\).  Then every zero in the closed
right half-plane lies strictly inside the half-disc
\(\{\Re\lambda\ge0,\ |\lambda|\le R\}\), so its semicircular boundary is
zero-free uniformly for \(k\in I\).  On every closed
subinterval of \(I\) containing no \(k_n\), the imaginary-axis part of the
boundary is also zero-free.  The argument principle applied to this
half-disc therefore shows that the number of zeros in the open right
half-plane, counted with multiplicity, is constant there.  At \(k_n\) the
only boundary zeros are the simple pair \(\pm i\omega_n\), and
\eqref{eq:crossing-direction} shows that precisely two zeros enter the
right half-plane.  Starting from the small-\(k\) count obtained above gives
zero unstable roots on \((0,k_0)\) and exactly two on \((k_0,k_1)\).

Finally, zeros of this retarded quasipolynomial are isolated and there are
only finitely many in each half-plane \(\{\Re\lambda\ge-\varepsilon\}\).
For a fixed \(k\in(k_0,k_1)\), the absence of imaginary zeros therefore
implies that the remaining zeros have spectral bound strictly smaller than
zero.  This proves all assertions.
\end{proof}

The preceding calculation uses the fixed equilibrium lag \(r_*\).
Along a nonlinear solution the lag can vary even within a single
excursion above or below capacity.  To define slow oscillation, we
compare the duration of each excursion with the lag at its end.

\begin{definition}[Slow oscillation]\label{def:slow}
A nonconstant solution of \eqref{eq:x}--\eqref{eq:z} is called
\emph{slowly oscillating} if consecutive zeros \(s_1<s_2\) of its centered
rate \(v=x-c\) satisfy
\begin{equation}\label{eq:slow}
 s_1<s_2-z(s_2)-1=\eta(s_2).
\end{equation}
\end{definition}

In other words, by the time the rate crosses capacity at \(s_2\),
the observation time \(\eta(s_2)\) has already passed the preceding
crossing \(s_1\).  We use this ordering to choose the return time.

\section{The return section and the maps
\texorpdfstring{\(P,Q,R\)}{P,Q,R}}\label{sec:return}

Consider a trajectory that crosses capacity downwards and then upwards.
At the upward crossing, part of the preceding negative arc still lies
in the active history.  As the observation time advances, the left
endpoint of the active interval moves past this arc.  We take the
return at the instant when that endpoint reaches the upward crossing.
We shall show that the centered rate on the interval then starts at
zero and increases throughout.

The length of the interval retained in this way depends on the waiting
time at return.  To take convex combinations of histories of different
lengths, we first represent them on a common interval of length one.
The map \(Q\) stretches a history back to its original length so that
we can follow the solution in the original time variable, and \(R\)
returns the new history to the unit interval.  Since this change of
scale can increase a Lipschitz constant by a factor of at most \(r\),
we keep track of the bounds before and after rescaling.  Set
\begin{equation}\label{eq:K0K1}
 K_0=\max_{(v,w)\in[A,B]\times J}|f(v)+g(w)|,
 \qquad
 K_1=rK_0.
\end{equation}
Let \(L_f\) and \(L_g\) be Lipschitz constants of \(f\) and \(g\) on
their respective closed domains, and put
\begin{equation}\label{eq:L0L1}
 L_0=L_f+L_g,
 \qquad
 L_1=1+rL_0.
\end{equation}
We work with the shifted rate-history component
\[
 \cX=\left\{\phi\in C([-r,0],\R):
 \phi([-r,0])\subset[A,B],\ \lip(\phi)\le K_1\right\}.
\]
Apply Theorem~\ref{thm:semiflow} with \(K=K_1\), hence with first
phase-space component \(\cX_{K_1}\).  Translating that component by \(-c\)
gives \(\cX\), because
\begin{equation}\label{eq:centered-phase-relation}
 \cX=\left\{\phi\in C([-r,0],\R):
 \phi+c\in\cX_{K_1}\right\}.
\end{equation}
Translation preserves the product distance and therefore also preserves the
Lipschitz estimate \eqref{eq:semiflow-Lipschitz}.  We use the same symbol
\(\Theta\) for the resulting translated semiflow on \(\cX\times\cZ\), namely
\[
 \Theta(t,\phi,\zeta)=\bigl(v_t^{\phi,\zeta},z^{\phi,\zeta}(t)\bigr).
\]
Only the rate has been translated in this phase space.  The second
coordinate \(\zeta\) is the reported waiting time, so the equilibrium
has second coordinate \(z_*\).  For the two representations define
\begin{align}
 \cP_1={}&\left\{(\psi,\zeta)\in C([-1,0],\R)\times[0,z_*]:
 \psi(-1)=0\right\},
 \label{eq:P1space}\\
 \cP_r={}&\left\{(\phi,\zeta)\in C([-r,0],\R)\times[0,z_*]:
 \phi(s)=0\ \text{for }-r\le s\le-\zeta-1\right\}.
 \label{eq:Prspace}
\end{align}
For \((\psi,\zeta)\in \cP_1\) with \(\psi\ge0\) nondecreasing, set
\begin{equation}\label{eq:section-amplitude}
 m(\psi,\zeta)=\psi(0)+z_*-\zeta
 =\norm{(\psi,\zeta)-(0,z_*)}.
\end{equation}
The compact convex set on which Browder's theorem will be applied is
\begin{equation}\label{eq:V}
\begin{split}
 \cV_{K_1}=\bigl\{(\psi,\zeta)\in \cP_1:\;&
 0\le\psi(s)\le B\quad(-1\le s\le0),\\
 &s_1<s_2\ \Longrightarrow\ \psi(s_1)\le\psi(s_2),\\
 &\lip(\psi)\le K_1,\qquad
 \lip(\psi)\le L_1m(\psi,\zeta)\bigr\}.
\end{split}
\end{equation}
Notice that
\begin{equation}\label{eq:equilibrium-section}
 e_1=(0,z_*)\in\cV_{K_1}
\end{equation}
represents the equilibrium.

The two Lipschitz bounds in \eqref{eq:V} serve different purposes.
The absolute bound gives a common modulus of continuity for the entire
section.  The relative bound controls the shape of small histories.
In fact, after division by the distance \(m(\psi,\zeta)\) from the
equilibrium, every nontrivial history on the section still has
Lipschitz constant at most \(L_1\).  This is the compactness property
needed when we pass to the linearized system.

The stretching map \(Q:\cP_1\to \cP_r\) is defined by
\begin{equation}\label{eq:Q}
 Q(\psi,\zeta)=(\phi,\zeta),
 \qquad
 \phi(s)=
 \begin{cases}
 0, & -r\le s\le-\zeta-1,\\[2mm]
 \displaystyle\psi\left(\frac{s}{\zeta+1}\right),
    & -\zeta-1\le s\le0.
 \end{cases}
\end{equation}
The squeezing map \(R:\cP_r\to \cP_1\) is defined by
\begin{equation}\label{eq:R}
 R(\phi,\zeta)=(\psi,\zeta),
 \qquad
 \psi(s)=\phi((\zeta+1)s),
 \quad -1\le s\le0.
\end{equation}

\begin{remark}[Properties of \(Q\) and \(R\)]
\label{rem:QR}
The maps \(Q\) and \(R\) are continuous.  Furthermore,
\begin{equation}\label{eq:QR-identities}
 RQ=\operatorname{id}_{\cP_1},
 \qquad
 QR=\operatorname{id}_{\cP_r}.
\end{equation}
The set \(\cV_{K_1}\) is a compact, convex, infinite-dimensional subset
of \(C([-1,0],\R)\times\R\).
For continuity we use the argument of
\cite[Proposition~4.14]{BalazsKrisztin2020}.  Measuring the rate relative to
the capacity \(c\) leaves the change of time scale unaffected.
The identities follow by substitution, since the discarded part of
each stretched history is already zero.  For compactness and convexity,
compare \cite[Proposition~4.12]{BalazsKrisztin2020}.  Here the uniform
Lipschitz bound gives equicontinuity and the defining inequalities
are closed under uniform convergence.  The relative bound is preserved
by convex combinations because the amplitude in
\eqref{eq:section-amplitude} is affine on this set.
\end{remark}

Let
\begin{equation}\label{eq:D}
 \cD=Q(\cV_{K_1})\subset \cP_r.
\end{equation}
For \(u=(\phi,\zeta)\in\cD\), let
\((v^u,z^u)\) denote the solution of the original system, expressed in the
centered rate variable, with \(v_0^u=\phi\) and \(z^u(0)=\zeta\), and put
\[
 \eta^u(t)=t-z^u(t)-1.
\]
The equilibrium point in \(\cD\) is
\begin{equation}\label{eq:equilibrium-D}
 e_r=Qe_1=(0,z_*).
\end{equation}

To construct the return for a state other than the equilibrium,
we first examine how the rate can cross capacity.  In the equation
of Bal\'azs and Krisztin \cite{BalazsKrisztin2020}, the sign of the
sampled rate deviation determines the sign of the delayed feedback
term.  In \eqref{eq:w-equation} it determines the direction in which
the waiting time can change.  An increasing waiting time, for instance,
may still lie below its equilibrium value.  We therefore separate the
question of whether the crossings occur from that of how their order
follows from the equations.

For every \(u=(\phi,\zeta)\in\cD\setminus\{e_r\}\) we have
\(v^u(t)>0\) for all sufficiently small \(t>0\).  Indeed, either
\(\phi(0)>0\), or \(\phi=0\) and \(\zeta<z_*\), in which case
\(\dot v^u(0)=-g(\zeta-z_*)>0\).  Whenever the respective sets are
nonempty, we define the first two zeros after the initial time by
\begin{equation}\label{eq:first-two-zeros}
 \begin{split}
 t_1(u)&=\inf\{t>0:v^u(t)=0\},\\
 t_2(u)&=\inf\{t>t_1(u):v^u(t)=0\}.
 \end{split}
\end{equation}

The construction of the return map will use the following assumption,
which we call the return hypothesis~(R).  There exists \(T_0>0\) such
that, for every \(u\in\cD\setminus\{e_r\}\), both quantities in
\eqref{eq:first-two-zeros} are finite and satisfy \(t_2(u)\le T_0\).

For a single trajectory, two crossings can be detected from strict
signs at suitably chosen times, for instance by validated finite-time
enclosures.  Once transversality is established, the crossings persist
for nearby initial states.  Obtaining one time bound for the whole
section requires a separate argument, which we give in
Section~\ref{sec:verify}.

To determine the order of the sign changes, we associate with each zero
\(t_j\) the later time \(t_j^*\) at which the delayed argument reaches
\(t_j\).  Until then the equation for the waiting time still samples
the preceding arc.  We use this observation to establish the order of the
four times and the direction of each crossing.

\begin{proposition}[Automatic sign propagation]\label{prop:sign-propagation}
Assume \ref{H1}, and let \(u\in\cD\setminus\{e_r\}\) be such that both
zeros in \eqref{eq:first-two-zeros} are finite.  Put
\[
 t_j^*(u)=(\eta^u)^{-1}(t_j(u)),
 \qquad j=1,2.
\]
These inverse values exist because \eqref{eq:eta-slopes} makes
\(\eta^u\) strictly increasing and unbounded.
Then
\begin{align}
 &0<t_1(u)<t_1^*(u)<t_2(u)<t_2^*(u);
 \label{eq:R-order}\\
 &v^u(t)>0 &&\text{for }0<t<t_1(u),
 \nonumber\\
 &v^u(t)<0 &&\text{for }t_1(u)<t<t_2(u),
 \nonumber\\
 &v^u(t)>0 &&\text{for }t_2(u)<t\le t_2^*(u);
 \label{eq:R-signs}\\
 &z^u(t_1(u))>z_*,
 \qquad
 z^u(t_2(u))<z_*.
 \label{eq:R-delay-signs}
\end{align}
In particular, both zeros are transversal.
If (R) holds, then \(t_2^*(u)\le T_*=T_0+r\) uniformly in \(u\).
\end{proposition}

\begin{proof}
To determine the signs of \(v^u\), write \(w^u=z^u-z_*\).  By
\eqref{eq:first-two-zeros}, the initial positivity persists on
\((0,t_1)\).  The sign on \((t_1,t_2)\) depends on the direction of
the first crossing, which we now determine.

Until \(\eta^u(t)\) reaches \(t_1\), every delayed rate value is
nonnegative: initially this follows from the definition of \(\cD\), and
after time \(0\) it follows from \(v^u>0\) on \((0,t_1)\).
Consequently \(w^u\) is nondecreasing on \([0,t_1^*]\).  It must become
strictly positive before \(t_1\).  Otherwise \(w^u\le0\) on
\([0,t_1]\).  On every subinterval where \(v^u>0\), set
\[
 a_+(t)=\frac{f(v^u(t))}{v^u(t)}\ge0.
\]
Then
\[
 \dot v^u+a_+(t)v^u=-g(w^u)\ge0,
\]
so the integrating-factor formula prevents a positive solution from
reaching zero.  (If \(v^u(0)=0\), begin at a sufficiently small positive
time.)  Hence
\(w^u(t_1)>0\) and
\[
 \dot v^u(t_1)=-g(w^u(t_1))<0.
\]
For \(t\in(t_1,t_1^*]\) one has
\(w^u(t)\ge w^u(t_1)>0\).  Thus, at any zero in this interval,
\[
 \dot v^u(t)=-g(w^u(t))<0.
\]
Such a zero cannot be reached from the negative side following \(t_1\).
Therefore
\(t_1<t_1^*<t_2\).

On \([t_1^*,t_2^*]\), as long as \(\eta^u(t)<t_2\), the delayed rate is
nonpositive, so \(w^u\) is nonincreasing.  It must become strictly
negative before \(t_2\): if \(w^u\ge0\) up to \(t_2\), the same scalar
comparison applies to \(u=-v^u>0\).  Indeed, with
\[
 a_-(t)=-\frac{f(-u(t))}{u(t)}\ge0,
\]
one has \(\dot u+a_-(t)u=g(w^u)\ge0\), which prevents \(u\) from
returning to zero.
Thus
\[
 \dot v^u(t_2)=-g(w^u(t_2))>0.
\]
For \(t_2<t\le t_2^*\), the delayed argument traverses the last part
of \((t_1,t_2)\) and reaches its right endpoint.  Thus
\(w^u(t)\le w^u(t_2)<0\).  At a zero in this
interval one would have
\[
 \dot v^u(t)=-g(w^u(t))>0,
\]
so a downward recrossing is impossible.  This proves
\eqref{eq:R-signs}.  The two strict derivative formulas also exclude
zero intervals and establish the claimed transversality.  Finally,
\(t_j^*-t_j=z^u(t_j^*)+1\in[1,r]\); hence the ordering in
\eqref{eq:R-order} follows, and under (R),
\(t_2^*\le T_0+r=T_*\).
\end{proof}

The ordering just proved explains the choice of return time.
At \(t_2^*\) the active history begins at \(t_2\), where the centered
rate vanishes.  By \eqref{eq:eta-slopes}, every subsequent delayed
argument lies to the right of that zero.  We can therefore replace
the earlier values by zero without affecting the future evolution.
The resulting history is continuous and has the form required by
\(\cP_r\).  To define this truncation, let
\[
 G_r=\left\{(\chi,\xi)\in\cX\times[0,z_*]:
 \chi(-\xi-1)=0\right\}.
\]
Let \(\Gamma:G_r\to \cP_r\) be the truncation operator
\begin{equation}\label{eq:Gamma}
 \Gamma(\chi,\xi)=(\widehat\chi,\xi),
 \qquad
 \widehat\chi(s)=
 \begin{cases}
 0, & -r\le s\le-\xi-1,\\
 \chi(s), & -\xi-1\le s\le0.
 \end{cases}
\end{equation}
The defining condition of \(G_r\) guarantees that \(\widehat\chi\) is
continuous.

\begin{lemma}[Continuity of truncation]\label{lem:Gamma}
The map \(\Gamma:G_r\to \cP_r\) is continuous in the uniform product norm.
\end{lemma}

\begin{proof}
Let \((\chi_n,\xi_n)\to(\chi,\xi)\) in \(G_r\) as \(n\to\infty\), and write
\(\Gamma(\chi_n,\xi_n)=(\widehat\chi_n,\xi_n)\) and
\(\Gamma(\chi,\xi)=(\widehat\chi,\xi)\).  On the common active interval,
\[
 |\widehat\chi_n(s)-\widehat\chi(s)|
 \le\norm{\chi_n-\chi}_{[-r,0]}.
\]
On the interval between the two truncation points, one truncated function
is zero.  Suppose, for example, that \(\xi_n\ge\xi\).  Then for
\(-\xi_n-1\le s\le-\xi-1\),
\begin{align*}
 |\widehat\chi_n(s)|
 &\le |\chi_n(s)-\chi_n(-\xi_n-1)|\\
 &\le K_1|s+\xi_n+1|
 \le K_1|\xi_n-\xi|.
\end{align*}
The case \(\xi_n<\xi\) is identical.  Consequently,
\[
 \norm{\widehat\chi_n-\widehat\chi}_{[-r,0]}
 \le\norm{\chi_n-\chi}_{[-r,0]}+K_1|\xi_n-\xi|\to0
 \quad\text{as }n\to\infty.
\]
Together with \(\xi_n\to\xi\) as \(n\to\infty\), this proves continuity.
\end{proof}

Truncation moves its cut-off point as the delay varies.  The preceding
lemma controls this effect.  The time at which we truncate also varies
with the initial state.  For continuity of the return map we must track
the \emph{first} two zeros, including for histories that start with
zero rate deviation.

\begin{lemma}[Continuity of the first two crossing times]\label{lem:crossings}
If \(t_2(u)<\infty\), then the first two crossing times persist for all
initial states in a neighborhood of \(u\) and depend continuously on the
initial state.  In particular, if both crossings exist on
\(\cD\setminus\{e_r\}\), the functions \(u\mapsto t_j(u)\),
\(j=1,2\), are continuous there.
\end{lemma}

\begin{proof}
Fix \(u=(\phi,\zeta)\ne e_r\).  We first exclude spurious zeros close to
the initial time.  If \(\phi(0)>0\), continuity and
\eqref{eq:semiflow-Lipschitz} give \(\delta>0\) and a neighborhood
\(\mathcal N\) of \(u\) in \(\cD\) such that
\(v^{\widetilde u}(t)>0\) for
\(0\le t\le\delta\) and \(\widetilde u\in\mathcal N\).  If
\(\phi(0)=0\), positivity and monotonicity of \(\phi\) imply
\(\phi=0\).  Since \(u\ne e_r\), one has \(\zeta<z_*\), and hence
\[
 \dot v^u(0)=-g(\zeta-z_*)>0.
\]
The right-hand side \(-f(v)-g(w)\) is continuous.  After decreasing
\(\delta\) and \(\mathcal N\), it follows uniformly that
\(\dot v^{\widetilde u}(t)>0\) for \(0\le t\le\delta\); since every
member of \(\cD\) has nonnegative value at zero, again
\(v^{\widetilde u}(t)>0\) for \(0<t\le\delta\).

Proposition~\ref{prop:sign-propagation} gives strict sign changes and
nonzero derivatives at \(t_1=t_1(u)\) and \(t_2=t_2(u)\).  Choose
\(\varepsilon>0\) so small that the intervals
\(I_j=[t_j-\varepsilon,t_j+\varepsilon]\), \(j=1,2\), are disjoint,
\(\delta<t_1-\varepsilon\), and \(\dot v^u\) has a fixed nonzero sign on
each \(I_j\).  Uniform convergence of both \(v^{\widetilde u}\) and
\[
 \dot v^{\widetilde u}=-f(v^{\widetilde u})-g(w^{\widetilde u})
\]
on \([0,t_2+\varepsilon]\) shows, after shrinking \(\mathcal N\), that
each \(v^{\widetilde u}\) has exactly one zero in each \(I_j\).  On the
compact intervals
\([\delta,t_1-\varepsilon]\) and
\([t_1+\varepsilon,t_2-\varepsilon]\), the limiting centered rate
\(v^u\) is bounded away from zero, with positive and negative sign,
respectively.  Uniform
convergence preserves those signs.  Together with the initial-time argument,
this proves that the zeros in \(I_1,I_2\) are precisely the first and
second zeros; there are no earlier or intervening zeros.

Since \(\varepsilon\) may be chosen arbitrarily small, any sequence
\(u_n\to u\) as \(n\to\infty\) satisfies
\(t_j(u_n)\to t_j(u)\) as \(n\to\infty\), \(j=1,2\).  No
differentiability with respect to the initial state is used.
\end{proof}

Under (R) we can now follow each nontrivial initial state to the
return time and truncate the history there.  Keeping the equilibrium
fixed gives the return map \(P:\cD\to \cP_r\) defined by
\begin{equation}\label{eq:P}
 P(e_r)=e_r,
 \qquad
 P(u)=\Gamma\left(
 v^u_{t_2^*(u)},z^u(t_2^*(u))
 \right)
 \quad(u\ne e_r).
\end{equation}

By Proposition~\ref{prop:sign-propagation} the waiting time at return
is below \(z_*\).  To show that the returned history belongs to the
section, we must also prove that the rate increases throughout the
retained interval.  Its derivative is positive at \(t_2\).  What
keeps it positive until \(t_2^*\) is that the waiting time continues
to decrease unless it has reached its lower boundary.

\begin{proposition}[The image of the return map]\label{prop:P}
Assume \ref{H1}, \ref{H2}, and (R).  Then \(P\) is continuous and
\begin{equation}\label{eq:P-image}
 P(\cD)\subset\cD_0,
\end{equation}
where
\begin{equation}\label{eq:D0}
\begin{split}
 \cD_0=\bigl\{(\phi,\zeta)\in \cP_r:\;&
 0\le\phi(s)\le B\quad(-r\le s\le0),\\
 &s_1<s_2\ \Longrightarrow\ \phi(s_1)\le\phi(s_2),\\
 &\lip(\phi)\le K_0,\qquad
 \lip(\phi)\le L_0\bigl(\phi(0)+z_*-\zeta\bigr)\bigr\}.
\end{split}
\end{equation}
\end{proposition}

\begin{proof}
Fix \(u\ne e_r\) and abbreviate
\(t_2=t_2(u)\), \(t_2^*=t_2^*(u)\), and
\(\xi=z^u(t_2^*)\).  Since
\(\eta^u(t_2^*)=t_2\),
\[
 v^u_{t_2^*}(-\xi-1)=v^u(t_2)=0.
\]
Therefore \(P(u)\in \cP_r\).  Equations \eqref{eq:R-delay-signs} and
\eqref{eq:v-equation} imply
\[
 0<\dot v^u(t_2)=-g(z^u(t_2)-z_*),
\]
and hence \(z^u(t_2)<z_*\).  On \([t_2,t_2^*]\), the delayed rate
\(v^u(\eta^u(t))\) is nonpositive by
\eqref{eq:R-order}--\eqref{eq:R-signs}.  Proposition~\ref{prop:centered-system}
then shows that \(z^u\) is nonincreasing on this interval.  This proves
\(0\le\xi<z_*\).

It remains to prove monotonicity of the returned rate segment.  Here the
returned interval is \([t_2,t_2^*]\): after translation by \(t_2^*\), this
is exactly the active history interval \([-\xi-1,0]\) retained by
\(\Gamma\).  Put \(p=\dot v^u\).  Since \(v^u,w^u\) are absolutely continuous and
\(f,g\) are \(C^1\), the function
\(p=-f(v^u)-g(w^u)\) is absolutely continuous on \([t_2,t_2^*]\).  Since
\(z^u\) is nonincreasing on \([t_2,t_2^*]\), one has almost everywhere
\begin{equation}\label{eq:p-inequality}
 p'(t)+f'(v^u(t))p(t)
 =-g'(w^u(t))\dot w^u(t)\ge0.
\end{equation}
Moreover, \(p(t_2)=-g(w^u(t_2))>0\).  Multiplication of
\eqref{eq:p-inequality} by
\[
 \exp\left(\int_{t_2}^t f'(v^u(s))\,ds\right)
\]
and integration gives
\begin{equation}\label{eq:p-positive}
 p(t)\exp\left(\int_{t_2}^t f'(v^u(s))\,ds\right)
 \ge p(t_2)>0.
\end{equation}
The estimate remains valid across switching times by continuity.  If the
lower boundary \(z=0\) is reached, then \(\dot w=0\) while the delayed rate
is negative, so the right-hand side of \eqref{eq:p-inequality} is zero and
the same integrating-factor estimate applies.  Hence \(v^u\) is strictly
increasing on \([t_2,t_2^*]\).  Together with \eqref{eq:R-signs}, this gives the first
two conditions in \eqref{eq:D0}.  The differential equation and
\eqref{eq:K0K1} give \(\lip(v^u)\le K_0\).

For the relative estimate, \(w^u\) is negative and nonincreasing on
\([t_2,t_2^*]\), whereas \(v^u\) is nonnegative and increasing.  Thus,
with \(\xi=z^u(t_2^*)\),
\[
 |w^u(t)|\le z_*-\xi,\qquad
 0\le v^u(t)\le v^u(t_2^*)\quad(t_2\le t\le t_2^*).
\]
The Lipschitz bounds for \(f,g\) consequently give
\[
 |\dot v^u(t)|
 \le L_f v^u(t)+L_g|w^u(t)|
 \le L_0\bigl(v^u(t_2^*)+z_*-\xi\bigr).
\]
This is the last condition in \eqref{eq:D0}, and proves
\eqref{eq:P-image}.

Equation \eqref{eq:R-delay-signs} also gives
\[
 \dot v^u(t_1)=-g(z^u(t_1)-z_*)<0,
 \qquad
 \dot v^u(t_2)=-g(z^u(t_2)-z_*)>0.
\]
Thus both zeros are simple and transversal.
Lemma~\ref{lem:crossings} gives continuity of \(t_1,t_2\) on
\(\cD\setminus\{e_r\}\).  Estimate
\eqref{eq:eta-slopes} and uniform convergence of \(\eta^u\) then give
continuity of \(t_1^*,t_2^*\).  Lemma~\ref{lem:Gamma} proves continuity of
\(P\) away from \(e_r\).

At the equilibrium the centered rate vanishes identically, so there
is no isolated crossing time to follow.  Here we use the uniform bound
in (R).  Let \(u_n\to e_r\) as \(n\to\infty\), omitting any
terms equal to the equilibrium.  Then \(t_2^*(u_n)\le T_*\).  The set
\(\cD=Q(\cV_{K_1})\) is compact by Remark~\ref{rem:QR}.  Continuity
of \(\Theta\) is therefore uniform on the compact set
\([0,T_*]\times\cD\), and it implies
\[
 \sup_{0\le t\le T_*}
 \norm{\Theta(t,u_n)-\Theta(t,e_r)}\to0
 \quad\text{as }n\to\infty.
\]
Since \(\Theta(t,e_r)=e_r\), the untruncated return states converge to
\(e_r\) as \(n\to\infty\), and Lemma~\ref{lem:Gamma} yields
\(P(u_n)\to e_r\) as \(n\to\infty\).  Therefore
\(P\) is continuous at the equilibrium as well.
\end{proof}

\begin{corollary}[The convex return map]\label{cor:Pi}
Assume the hypotheses of Proposition~\ref{prop:P}.  Then
\begin{equation}\label{eq:Pi}
 \Pi=R\circ P\circ Q:
 \cV_{K_1}\longrightarrow\cV_{K_1}
\end{equation}
is continuous.
\end{corollary}

\begin{proof}
The map \(Q\) sends \(\cV_{K_1}\) into \(\cD\).  By
Proposition~\ref{prop:P}, \(P(\cD)\subset\cD_0\).  If
\((\phi,\zeta)\in\cD_0\) and
\(R(\phi,\zeta)=(\psi,\zeta)\), then monotonicity and the range bounds are
preserved, while
\[
 \lip(\psi)
 \le(\zeta+1)\lip(\phi)
 \le rK_0=K_1.
\]
In addition,
\[
 \lip(\psi)
 \le rL_0\bigl(\phi(0)+z_*-\zeta\bigr)
 \le L_1m(\psi,\zeta).
\]
Thus \(R(\cD_0)\subset\cV_{K_1}\).  Continuity follows from
Remark~\ref{rem:QR} and Proposition~\ref{prop:P}.
\end{proof}

\begin{remark}[Relation with Propositions~4.8--4.13 of
\cite{BalazsKrisztin2020}]\label{rem:alpha}
Consider a history for which the centered rate vanishes identically.
In the delayed-rate model of \cite{BalazsKrisztin2020} the rate then
stays at its equilibrium value even if the initial delay is positive.
The queue drains, but changing the sampling time has no effect on a
constant rate.  The authors exclude these data from the nontrivial
part of their section by the barrier \(\phi(0)\ge\alpha(\zeta)\).
Propositions~4.8--4.13 of that paper construct \(\alpha\) and establish
invariance.

For the present system take \((\phi,\zeta)=(0,\zeta)\) with
\(\zeta<z_*\).  The initial delay alone now initiates a positive
excursion, since
\[
 \dot v(0)=-g(\zeta-z_*)>0.
\]
We can therefore include these states in the closed convex section
\(\cV_{K_1}\) without an auxiliary barrier \(\alpha\).  There is also
a difference in the monotonicity condition.  The earlier construction
requires monotonicity of an exponentially weighted rate history.  Here
\eqref{eq:p-positive} gives monotonicity of the returned rate itself.
Proposition~\ref{prop:P} and Corollary~\ref{cor:Pi} show how these
properties are preserved under (R).
\end{remark}

\section{Ejectivity and the fixed point}\label{sec:fixed}

The stationary queue already gives a fixed point of the return map
\(\Pi\), namely \(e_1\).  To find a second one we use the behavior of
nearby iterates.  We shall show that every sufficiently close
nontrivial state eventually leaves a fixed neighborhood of \(e_1\)
under iteration.  Browder's theorem guarantees a fixed point without
this property, so it must be distinct from \(e_1\).

\begin{definition}[Ejective fixed point]\label{def:ejective}
Let \(C\) be a subset of a Banach space and \(F:C\to C\) be continuous.
A fixed point \(p\in C\) is \emph{ejective} if there is a relatively open
neighborhood \(U\) of \(p\) in \(C\) such that, for every
\(x\in U\setminus\{p\}\), there is an integer \(m\ge1\) for which
\(F^m(x)\) lies outside \(U\).
\end{definition}

\begin{theorem}[Browder's nonejective fixed-point theorem]
\label{thm:Browder}
Let \(E\) be a Banach space, let \(C\subset E\) be a compact, convex,
infinite-dimensional set, and let \(F:C\to C\) be continuous.  Then \(F\)
has a nonejective fixed point \cite{Browder1965}; see also
\cite[Theorem~B]{BalazsKrisztin2020}.
\end{theorem}

\subsection{The linear phase space and the tangent cone}

The unstable characteristic pair identifies directions in which
solutions of the linearized system grow.  To prove ejectivity we
need to know whether a sequence of states on the return section can
approach the equilibrium along a stable direction.  We address this
question by comparing the spectral decomposition of the linearized
system with the limiting directions obtained by rescaling the section.

The natural real phase space for \eqref{eq:linearized-system} is
\begin{equation}\label{eq:Xstar}
 X_*=C([-r_*,0],\R)\times\R,
 \qquad
 \text{with norm}\qquad
 \norm{(\phi,\delta)}_*=\norm{\phi}_{[-r_*,0]}+|\delta|.
\end{equation}
For \(\xi=(\phi,\delta)\in X_*\), let
\(\mathcal T(t)\xi=(V_t,W(t))\), where \((V,W)\) solves
\eqref{eq:linearized-system}, \(V_0=\phi\), and \(W(0)=\delta\).
This defines a strongly continuous semigroup.  It is eventually compact.
Indeed, if \(B\subset X_*\) is bounded and \(t\ge r_*\), the
variation-of-constants formula and Gronwall's inequality give uniform bounds for \(V\),
\(W\), \(V'\), and \(W'\) on the finite intervals needed to form
\(\mathcal T(t)B\).  The first components of \(\mathcal T(t)B\) are therefore
uniformly bounded and equi-Lipschitz on \([-r_*,0]\), while the second
component is finite dimensional.  Arzel\`a--Ascoli proves relative
compactness.  The generator is
\begin{equation}\label{eq:generator}
 \begin{split}
 \cA(\phi,\delta)&=\left(\phi',\frac1c\phi(-r_*)\right),\\
 D(\cA)&=\left\{(\phi,\delta)\in C^1([-r_*,0],\R)\times\R:
 \phi'(0)=-\mu\phi(0)-\nu\delta\right\}.
 \end{split}
\end{equation}
By the characteristic-root theorem for retarded equations
\cite[Chapter~VII, Theorem~2.1]{HaleVerduynLunel1993}, the spectrum of
\(\cA\) consists precisely of the zeros of \eqref{eq:characteristic}, with
algebraic multiplicity.

Let \(X_{*,\C}\) be the complexification of \(X_*\), and let
\(\cA_{\C}\) be the complexified generator.  Under the spectral condition
\begin{equation}\label{eq:E-spectral}
 k_0<\frac\nu c<k_1,
\end{equation}
Theorem~\ref{thm:spectral} gives exactly two right-half-plane roots counted
with algebraic multiplicity.  Hence the conjugate pair
\(\lambda_u=\alpha+i\beta\), \(\overline{\lambda_u}\) is simple
throughout this interval; a multiple nonreal pair would contribute at least
four roots.
Choose a conjugation-invariant contour \(\Gamma_u\) enclosing only
\(\lambda_u=\alpha+i\beta\) and
\(\overline{\lambda_u}\).  The complex Riesz projection is
\[
 \pi_{u,\C}=\frac{1}{2\pi i}
 \int_{\Gamma_u}(\lambda I-\cA_{\C})^{-1}\,d\lambda.
\]
It commutes with conjugation and hence restricts to a bounded real
projection \(\pi_u\) on \(X_*\).  With
\[
 E^u=\operatorname{ran}\pi_u,
 \qquad E^s=\ker\pi_u,
\]
the spectral decomposition theorem for retarded equations gives
\begin{equation}\label{eq:spectral-splitting}
 X_*=E^u\oplus E^s,
 \qquad \dim E^u=2.
\end{equation}
Moreover, there are \(M_s,M_u,\sigma>0\) such that
\begin{equation}\label{eq:dichotomy}
 \norm{\mathcal T(t)\xi_s}_*
 \le M_s e^{-\sigma t}\norm{\xi_s}_*,
 \qquad
 \norm{\mathcal T(t)\xi_u}_*
 \ge M_u^{-1}e^{\alpha t}\norm{\xi_u}_*
\end{equation}
for \(t\ge0\), \(\xi_s\in E^s\), and \(\xi_u\in E^u\).
The first estimate follows because the stable spectral bound is negative.
For the second, there is a real isomorphism \(S:E^u\to\R^2\) such that
\[
 S\mathcal T(t)|_{E^u}S^{-1}
 =e^{\alpha t}
 \begin{pmatrix}
  \cos(\beta t)&-\sin(\beta t)\\
  \sin(\beta t)& \cos(\beta t)
 \end{pmatrix}.
\]
Equivalence of norms on \(\R^2\) gives the lower estimate in
\eqref{eq:dichotomy}.  These are consequences of the spectral decomposition
theorem for retarded equations; see
\cite[Chapter~VII, Theorem~3.1]{HaleVerduynLunel1993}.

The nonlinear phase space uses the maximum history length \(r\),
whereas the linearized equation uses only the equilibrium lag \(r_*\).
For a point of the section the active interval has length at most
\(r_*\), since \(\zeta\le z_*\).  Restricting its rate history to
\([-r_*,0]\) therefore loses only zeros.  We center the delay at the
same time so that both coordinates measure deviations from equilibrium.

Define the active restriction
\[
 \mathfrak r:\cP_r\longrightarrow X_*,
 \qquad
 \mathfrak r(\phi,\zeta)
 =\bigl(\phi|_{[-r_*,0]},\zeta-z_*\bigr).
\]
The sequential tangent cone relevant to the rescaling argument is
\[
 T_{\cD}(e_r)=
 \left\{\xi\in X_*:
 \begin{array}{l}
 \text{there are }u_n\in\cD\setminus\{e_r\}\text{ and }a_n>0
 \text{ such that}\\
 u_n\to e_r,\quad a_n\downarrow0,\quad
 \displaystyle
 \frac{\mathfrak r(u_n)-\mathfrak r(e_r)}{a_n}\longrightarrow\xi
 \quad\text{as }n\to\infty
 \end{array}
 \right\}.
\]
Here \(\mathfrak r(e_r)=0\).
Set
\begin{equation}\label{eq:tangent-cone-r}
 \cK_*=\left\{(\phi,\delta)\in X_*:
 \begin{array}{l}
 \phi(-r_*)=0,\\
 \phi(s)\ge0\quad(-r_*\le s\le0),\\
 s_1<s_2\Longrightarrow\phi(s_1)\le\phi(s_2)
 \quad(-r_*\le s_1<s_2\le0),\\
 \delta\le0
 \end{array}
 \right\}.
\end{equation}

\begin{lemma}[The tangent cone]\label{lem:tangent-cone}
One has \(T_{\cD}(e_r)\subset\cK_*\).
\end{lemma}

\begin{proof}
Write \(u_n=(\phi_n,\zeta_n)\).  Since \(u_n\in\cD\),
\(\zeta_n\le z_*\), \(\phi_n\ge0\), and \(\phi_n\) is nondecreasing.
Moreover,
\[
 \phi_n(s)=0\quad\text{for }s\le-\zeta_n-1,
 \qquad
 -\zeta_n-1\ge-r_*.
\]
The convergence \(u_n\to e_r\) as \(n\to\infty\) also gives
\(-\zeta_n-1\to-z_*-1=-r_*\) as \(n\to\infty\).
Consequently \(\phi_n(-r_*)=0\).  Division by a positive number preserves
all these inequalities, and uniform convergence on \([-r_*,0]\), together
with convergence of the second component, preserves them in the limit.
This proves the assertion.  Notice that the moving cut-off converges to
\(-r_*\); no zero extension on the larger interval \([-r,0]\) is used.
\end{proof}

\subsection{A direct cone--spectral separation}

It remains to show that no nonzero direction in \(\cK_*\) lies in
the stable subspace.  For real initial data the coefficients of the
two unstable modes are complex conjugates, so it suffices to compute
one of them.  We obtain it as a residue of the Laplace transform of
the rate.  The formula separates the contribution of the initial
waiting time from that of the rate history, a distinction that will
be useful when the latter vanishes identically.

\begin{lemma}[Laplace residues and the unstable projection]
\label{lem:residue}
Let \(\xi=(\phi,\delta)\in X_*\), and let \(\widehat V\) be the Laplace
transform of the first component of \(\mathcal T(t)\xi\).  For
\(\Re\lambda\) sufficiently large,
\begin{equation}\label{eq:laplace-residue}
 \widehat V(\lambda)
 =\frac{N_\xi(\lambda)}{\Delta(\lambda,\nu/c)},
 \qquad
 N_\xi(\lambda)
 =\lambda\phi(0)-\nu\delta
 -\frac{\nu}{c}\int_{-r_*}^0
 e^{-\lambda(r_*+s)}\phi(s)\,ds.
\end{equation}
The quotient on the right is the meromorphic continuation of
\(\widehat V\).  At the simple unstable root,
\begin{equation}\label{eq:unstable-residue}
 \operatorname*{Res}_{\lambda=\lambda_u}\widehat V(\lambda)
 =\frac{N_\xi(\lambda_u)}
 {\partial_\lambda\Delta(\lambda_u,\nu/c)}.
\end{equation}
For real \(\xi\),
\begin{equation}\label{eq:residue-characterization}
 \xi\in E^s
 \quad\Longleftrightarrow\quad
 N_\xi(\lambda_u)=0.
\end{equation}
\end{lemma}

\begin{proof}
Taking Laplace transforms of \eqref{eq:linearized-system} first in a
right half-plane of convergence gives
\begin{align*}
 (\lambda+\mu)\widehat V(\lambda)+\nu\widehat W(\lambda)
 &=\phi(0),\\
 \lambda\widehat W(\lambda)-\delta
 &=\frac1c\left[
 e^{-\lambda r_*}\widehat V(\lambda)
 +\int_{-r_*}^0e^{-\lambda(r_*+s)}\phi(s)\,ds\right].
\end{align*}
Eliminating \(\widehat W\) gives \eqref{eq:laplace-residue}.  Its
right-hand side is meromorphic on \(\C\), so uniqueness of analytic
continuation gives the stated continuation.  Since \(\lambda_u\) is a
simple zero of \(\Delta\), the elementary quotient rule for residues gives
\eqref{eq:unstable-residue}.

The complex unstable spectral component has the form
\(Cq e^{\lambda_u t}\), together with its conjugate, where the eigenvector
\(q\) may be normalized to have first component \(1\); its second
component is then \(-(\lambda_u+\mu)/\nu\).  Accordingly, the coefficient
\(C\) is zero exactly when the first component has zero residue at
\(\lambda_u\).  The conjugate residue vanishes simultaneously for real
\(\xi\).  Thus both unstable coefficients vanish exactly when
\(\pi_u\xi=0\), which is \eqref{eq:residue-characterization}.
\end{proof}

\begin{proposition}[Cone--spectral separation]\label{prop:cone-separation}
Under \eqref{eq:E-spectral},
\begin{equation}\label{eq:E-cone-separation}
 \cK_*\cap E^s=\{0\}.
\end{equation}
\end{proposition}

\begin{proof}
Let \(\lambda_u=\alpha+i\beta\), with \(\alpha,\beta>0\), be the unstable
root.  Taking imaginary parts of
\(\Delta(\lambda_u,\nu/c)=0\) gives
\[
 \beta(2\alpha+\mu)
 =\frac{\nu}{c}e^{-\alpha r_*}\sin(\beta r_*).
\]
Thus \(\sin(\beta r_*)>0\).  Theorem~\ref{thm:spectral} gives exactly two
right-half-plane roots counted with multiplicity, so the pair is simple
and varies continuously with \(k\in(k_0,k_1)\).  As \(k\downarrow k_0\),
it approaches \(\pm i\omega_0\), where
\(0<\omega_0r_*<\pi/2\).  It cannot pass from the first positive sine
interval to another without meeting \(\sin(\beta r_*)=0\).  Hence
\begin{equation}\label{eq:beta-sector}
 0<\beta r_*<\pi.
\end{equation}

Now suppose \(\xi=(\phi,\delta)\in\cK_*\).  From
\eqref{eq:beta-sector},
\begin{align*}
 \Im N_\xi(\lambda_u)
 &=
 \beta\phi(0)+\frac{\nu}{c}
 \int_{-r_*}^0 e^{-\alpha(r_*+s)}
 \sin\!\bigl(\beta(r_*+s)\bigr)\phi(s)\,ds\\
 &\ge \beta\phi(0).
\end{align*}
If \(\phi\ne0\), monotonicity and nonnegativity give \(\phi(0)>0\), so
this imaginary part is strictly positive.  If \(\phi=0\), then
\(N_\xi(\lambda_u)=-\nu\delta\), which vanishes with \(\delta\le0\) only
when \(\delta=0\).  Hence no nonzero element of \(\cK_*\) belongs to
\(E^s\), by Lemma~\ref{lem:residue}.
\end{proof}

\begin{corollary}[Uniform unstable component]\label{cor:uniform-unstable}
The normalized set
\[
 \Sigma_{L_1}=
 \left\{(\phi,\delta)\in\cK_*:
 \norm{(\phi,\delta)}_*=1,\ \lip(\phi)\le L_1\right\}
\]
is compact, and there is \(d_u>0\) such that
\[
 \norm{\pi_u\xi}_*\ge d_u
 \qquad(\xi\in\Sigma_{L_1}).
\]
\end{corollary}

\begin{proof}
Compactness follows from the uniform bound, the common Lipschitz constant,
and Arzel\`a--Ascoli.  Proposition~\ref{prop:cone-separation} shows that
the continuous function \(\xi\mapsto\norm{\pi_u\xi}_*\) is positive on
this compact set, so its minimum is positive.
\end{proof}

\subsection{From the linearized system to the return map}

We next relate the iterates of \(\Pi\) to successive points on a
single trajectory.  Since each return discards part of the rate
history, we first explain why the retained part suffices both to
restart the solution and, at a fixed point, to extend it periodically.

\begin{remark}[Restart and periodic extension]
\label{rem:restart-extension}
Two elementary continuation facts will be used below.  First, let
\((\phi_1,\zeta)\) and \((\phi_2,\zeta)\) be centered initial states for the
original system such that
\begin{equation}\label{eq:active-history-equality}
 \phi_1(s)=\phi_2(s)
 \qquad(-\zeta-1\le s\le0).
\end{equation}
Their solutions have identical centered rates and delays for \(t\ge0\), and
their reconstructed queues agree for \(t\ge-\zeta-1\).  Indeed, queue
reconstruction starts from the common value \(c\zeta\) at
\(-\zeta-1\), while \eqref{eq:eta-slopes} ensures by strict monotonicity
of the delayed-time map
that no subsequent delayed evaluation uses the discarded part of either
history; uniqueness and the method of steps then give the assertion.

Second, suppose a forward solution \((x,y,z)\) of
\eqref{eq:x}--\eqref{eq:z}, together with its active initial histories,
satisfies
\[
 x(t+T)=x(t),\qquad y(t+T)=y(t),\qquad z(t+T)=z(t)
 \qquad(t\ge0)
\]
for some \(T>0\).  Its \(T\)-periodic extension to \(\R\) is a global
two-sided solution.  To see the only point not supplied by local
translation, write \(\bar\eta(t)=t-\bar z(t)-1\).  Periodicity gives
\begin{equation}\label{eq:eta-periodic-shift}
 \bar\eta(t+T)=\bar\eta(t)+T,
\end{equation}
so delayed arguments cross every period junction consistently and the
identity \(\bar z(t)=c^{-1}\bar y(\bar\eta(t))\) is inherited from a
nonnegative translate of the forward solution.
\end{remark}

Suppose that an entire sequence of returns stays close to the
equilibrium.  Hypothesis~(R) bounds the time between returns, so the
semiflow estimate controls the intervening trajectory as well.  The
proof uses this bound to obtain a bounded solution of the linearized
system after rescaling.  Starting at a return whose amplitude is at
least half the supremum ensures that the limiting solution is nonzero.

\begin{proposition}[Ejectivity]\label{prop:ejective}
Assume (R) and \eqref{eq:E-spectral}.  Then the fixed point
\(e_1=(0,z_*)\) of \(\Pi\) is ejective in \(\cV_{K_1}\).
\end{proposition}

\begin{proof}
Suppose that \(e_1\) is not ejective.  For every \(n\ge1\), choose a
nontrivial initial point \(p_n\in\cV_{K_1}\) such that the complete forward
\(\Pi\)-orbit of \(p_n\) remains in the ball of radius \(1/n\) about
\(e_1\).  The relative Lipschitz condition in \eqref{eq:V} gives
compactness after normalization for \(p_n\) and all its iterates
after stretching.

Put
\[
 u_{n,m}=Q\Pi^m(p_n),
 \qquad
 b_{n,m}=\norm{u_{n,m}-e_r},
\]
and note from \(QR=\operatorname{id}_{\cP_r}\) that
\(u_{n,m+1}=P(u_{n,m})\).  With the product norms used above, \(Q\)
preserves distance from the equilibrium:
\[
 b_{n,m}=\norm{\Pi^m(p_n)-e_1}.
\]
Let
\[
 a_n=\sup_{m\ge0}b_{n,m}.
\]
Then \(0<a_n\le1/n\).  Passing to a subsequence, assume
\(a_n\downarrow0\) as \(n\to\infty\).  There is \(m_n\) such that
\begin{equation}\label{eq:half-sup}
 b_{n,m_n}\ge\frac12a_n.
\end{equation}

We next record the estimate needed for normalization by \(a_n\).
Apply \eqref{eq:semiflow-Lipschitz} on \([0,T_*]\), with the equilibrium as
the second initial state, and put
\[
 L_*=M e^{(1+L)T_*}.
\]
Then
\begin{equation}\label{eq:an-bound}
 \sup_{0\le t\le\tau_{n,m}}
 \norm{\Theta(t,u_{n,m})-e_r}
 \le L_*b_{n,m}\le L_*a_n,
\end{equation}
where \(\tau_{n,m}=t_2^*(u_{n,m})\le T_*\).  The estimate is uniform in
\(n,m\), because the constants \(M,L\) in
\eqref{eq:semiflow-Lipschitz} depend only on the fixed phase-space bounds,
the queue parameters, and the Lipschitz constants fixed in
\ref{W1}--\ref{W3}.  Also
\[
 \tau_{n,m}\ge t_2^*(u_{n,m})-t_2(u_{n,m})
 =z^{u_{n,m}}(t_2^*)+1\ge1.
\]
Hence successive returns cannot accumulate in finite time.  The restart
property in Remark~\ref{rem:restart-extension} shows that the solution segments
starting at the \(u_{n,m}\) concatenate to one forward trajectory.
Estimate \eqref{eq:an-bound} therefore bounds that complete trajectory by
\(L_*a_n\).

Shift its origin to \(u_{n,m_n}\), write the centered solution as
\((v_n,w_n)\), and set
\[
 V_n(t)=\frac{v_n(t)}{a_n},
 \qquad
 W_n(t)=\frac{w_n(t)}{a_n}.
\]
If \(u_{n,m}=(\phi_{n,m},\zeta_{n,m})\), the relative condition in
\eqref{eq:V} and the stretching formula give
\[
 \lip(\phi_{n,m})\le L_1b_{n,m}\le L_1a_n.
\]
Thus the normalized initial histories are equibounded and
equi-Lipschitz.  The equations and \eqref{eq:an-bound} give the same
properties for \(V_n,W_n\) on every compact forward interval.

Put \(d_*=\min\{z_*,q/c-z_*\}>0\).  The global concatenated estimate gives
\(|w_n(t)|\le L_*a_n<d_*\) for all \(t\ge0\) and all sufficiently large
\(n\).  Hence these trajectories remain strictly between the two
reflecting boundaries, and the interior equation
\(\dot w_n=h(v_n(\eta_n))\) applies.

First apply Arzel\`a--Ascoli to the normalized initial histories.  Next,
for each integer \(j\ge1\), apply it on \([-r_*,j]\), choosing nested
subsequences.  As \(n\to\infty\), the diagonal subsequence converges
uniformly on compact subintervals of \([-r_*,\infty)\) for the rate
and of the nonnegative half-line for the waiting time.  Denote the
two limits by \(V,W\), respectively.
Since every full history in \(\cP_r\) vanishes on \([-r,-r_*]\),
restriction to \([-r_*,0]\) preserves its uniform norm.  Consequently,
\[
 \frac{\norm{\mathfrak r(u_{n,m_n})}_*}{a_n}
 =\frac{b_{n,m_n}}{a_n}\ge\frac12.
\]
Thus the limiting initial state has norm at least \(1/2\), and
Lemma~\ref{lem:tangent-cone} places it in \(\cK_*\).

The bounds above also show that \(V,W\) are bounded on \([0,\infty)\).
To identify their equation, observe that
\[
 \eta_n(t)=t-r_*-a_nW_n(t)\longrightarrow t-r_*
\]
uniformly on compact intervals as \(n\to\infty\).  Equi-Lipschitz continuity then permits
passage through the moving evaluation point.  Taylor's formula, uniformly
on the relevant closed intervals, gives
\[
 \frac{f(a_nV_n)}{a_n}\to\mu V,
 \qquad
 \frac{g(a_nW_n)}{a_n}\to\nu W,
 \qquad
 \frac{h(a_nV_n)}{a_n}\to\frac1cV,
\]
uniformly on compact sets as \(n\to\infty\).  More explicitly, for \(t\ge0\) the normalized
functions satisfy
\begin{align*}
 V_n(t)
 &=V_n(0)-\int_0^t
 \left[
 \frac{f(a_nV_n(s))}{a_n}
 +\frac{g(a_nW_n(s))}{a_n}\right]\,ds,\\
 W_n(t)
 &=W_n(0)+\int_0^t
 \frac{h\!\left(a_nV_n(s-r_*-a_nW_n(s))\right)}{a_n}\,ds.
\end{align*}
Dominated convergence on each compact interval gives the corresponding
integral equations for \((V,W)\).  Hence \((V,W)\) is a nonzero bounded
solution of \eqref{eq:linearized-system}.

Proposition~\ref{prop:cone-separation} shows that its initial state
\(\xi\) has \(\pi_u\xi\ne0\).  Since \(\pi_u\) commutes with
\(\mathcal T(t)\), estimate \eqref{eq:dichotomy} yields
\[
 \norm{\mathcal T(t)\xi}_*
 \ge\frac{\norm{\mathcal T(t)\pi_u\xi}_*}{\norm{\pi_u}}
 \ge\frac{e^{\alpha t}}{M_u\norm{\pi_u}}\norm{\pi_u\xi}_*
 \longrightarrow\infty.
\]
Here the limit is taken as \(t\to\infty\).  This contradicts boundedness of
\((V,W)\).  Hence \(e_1\) is ejective.
\end{proof}

\begin{theorem}[Existence criterion]\label{thm:existence}
Assume that there exists \(z_*\in(0,q/c)\) such that
\(\widetilde f(c)=\widetilde g(z_*)\).  Assume further
\ref{W1}--\ref{W3} with \(K=K_1\), \ref{H1}, \ref{H2}, \(\mu>0\),
\begin{equation}\label{eq:main-spectral-range}
 k_0<\frac\nu c<k_1,
\end{equation}
and the return hypothesis (R).  Then system
\eqref{eq:x}--\eqref{eq:z} has a nonconstant slowly oscillating periodic
solution.  The stationary capacity equilibrium is
\begin{equation}\label{eq:capacity-equilibrium}
 (x_*,y_*,z_*)=(c,cz_*,z_*).
\end{equation}
The periodic solution oscillates about this equilibrium in the precise
sense that \(v=x-c\) has alternating positive and negative arcs satisfying
\eqref{eq:slow}.
\end{theorem}

\begin{proof}
By Remark~\ref{rem:QR}, \(\cV_{K_1}\) is a compact, convex,
infinite-dimensional subset of the Banach space
\(C([-1,0],\R)\times\R\).  Corollary~\ref{cor:Pi} gives a continuous map
\(\Pi:\cV_{K_1}\to\cV_{K_1}\).  Moreover,
\(Qe_1=e_r\), \(P(e_r)=e_r\), and \(R(e_r)=e_1\), so
\(\Pi(e_1)=e_1\).
All hypotheses of Theorem~\ref{thm:Browder} are therefore satisfied, and
that theorem provides a nonejective fixed point \(p_*\) of \(\Pi\).
Proposition~\ref{prop:ejective} shows that \(p_*\ne e_1\).

Let \(u_*=Qp_*\).  Since \(P(u_*)\in \cP_r\), the identities
\eqref{eq:QR-identities} imply
\[
 P(u_*)
 =QR(P(u_*))
 =Q\Pi(p_*)
 =Qp_*
 =u_*.
\]
Thus \(u_*\) is a nontrivial fixed point of \(P\).  Let
\(T=t_2^*(u_*)\), and abbreviate \(\zeta=z(0)\).  The identity
\(P(u_*)=u_*\) says precisely that
\begin{equation}\label{eq:truncated-fixed-point}
 z(T)=z(0)=\zeta,
 \qquad
 v(T+s)=v(s)\quad(-\zeta-1\le s\le0).
\end{equation}
Apply the restart statement in Remark~\ref{rem:restart-extension} to the
original solution and the solution shifted by \(T\).  Equation
\eqref{eq:truncated-fixed-point} gives equality of their active histories
and current delays.  Hence
\begin{equation}\label{eq:pointwise-periodicity}
 v(T+t)=v(t),
 \qquad
 z(T+t)=z(t),
 \qquad
 y(T+t)=y(t)
 \qquad(t\ge0).
\end{equation}
These pointwise identities suffice for periodicity.  The older parts
of the histories, discarded at the return, play no role in the
continuation.  Remark~\ref{rem:restart-extension} now shows that the
\(T\)-periodic extension is a global solution on \(\R\).

It remains to check slow oscillation.  Since \(T=t_2^*\),
\(\eta(T)=t_2\).  On the other hand, \eqref{eq:truncated-fixed-point}
gives
\[
 \eta(T)=T-z(T)-1=T-z(0)-1=T+\eta(0).
\]
Consequently,
\begin{equation}\label{eq:previous-zero}
 \eta(0)=t_2-T.
\end{equation}
Put \(t_0=t_2-T\).  Periodicity and the sign pattern in
\eqref{eq:R-signs} show that \(t_0<t_1<t_2\) are consecutive zeros.
Since \(t_1>0\) and \(\eta\) is
strictly increasing,
\[
 t_0=\eta(0)<\eta(t_1).
\]
Furthermore, \(t_1^*<t_2\) by \eqref{eq:R-order}, and hence
\[
 t_1=\eta(t_1^*)<\eta(t_2).
\]
Thus \eqref{eq:slow} holds separately for both adjacent pairs
\((t_0,t_1)\) and \((t_1,t_2)\).  Periodic repetition proves it for every
pair of consecutive zeros.
\end{proof}

\section{Verification of the global return hypothesis}\label{sec:verify}

By Theorem~\ref{thm:existence}, it remains to verify (R).  We first
show that every nontrivial trajectory starting on the section crosses
capacity twice.  We then bound the time of the second crossing
uniformly, paying particular attention to initial states close to
equilibrium.

If either crossing failed to occur, the rate would eventually stay on
one side of capacity.  The delayed rate would then do the same, forcing
the waiting time to vary monotonically.  We shall see that under these
circumstances the waiting time must approach its equilibrium value.
Once the queue is in the interior, we can differentiate the rate
equation to obtain a scalar equation of second order.  We begin with
the comparison lemma that rules out such an approach to equilibrium.
The lower bound on the gain arises when we complete the square in the
equation for the logarithmic derivative.

\begin{lemma}[Riccati exclusion]\label{lem:Riccati}
Let \(0\le T_0<T_1\), and let \(u\in C^2([T_0,\infty),\R)\) be positive
and satisfy \(u(t)\to0\) as \(t\to\infty\).  Suppose that, for
\(t\ge T_1\),
\begin{equation}\label{eq:asymptotic-scalar}
 u''(t)+a_1(t)u'(t)+a_2(t)u(\tau(t))=0,
\end{equation}
where \(a_1,a_2,\tau\) are continuous on \([T_1,\infty)\),
\[
 T_0\le\tau(t)<t,\qquad \tau(t)\to\infty
 \quad\text{as }t\to\infty,
\]
and
\[
 a_1(t)\to\mu>0,\qquad a_2(t)\to k>0
 \quad\text{as }t\to\infty.
\]
If \(k>\mu^2/4\), then such a solution does not exist.
\end{lemma}

\begin{proof}
After increasing \(T_1\), if necessary, assume \(a_2(t)>0\).
Extend \(a_1\) continuously to \([0,T_1]\); the choice of extension does
not affect the equation on \([T_1,\infty)\).  An integrating factor in
\eqref{eq:asymptotic-scalar} shows that
\[
 \left(\exp\left(\int_0^t a_1(s)\,ds\right)u'(t)\right)'
 =-a_2(t)\exp\left(\int_0^t a_1(s)\,ds\right)u(\tau(t))<0.
\]
Since a positive function converging to zero cannot remain nondecreasing,
it follows that \(u'(t)<0\) eventually.  Put
\[
 p(t)=-\frac{u'(t)}{u(t)}>0.
\]
Choose \(S\ge T_1\) such that \(u'(t)<0\) for \(t\ge S\).  Since
\(\tau(t)\to\infty\) as \(t\to\infty\), one also has \(\tau(t)\ge S\)
for all sufficiently large \(t\).  Thus monotonicity of \(u\) and
\(\tau(t)<t\) give
\[
 \frac{u(\tau(t))}{u(t)}\ge1,
\]
and differentiation yields the identity
\begin{align}
 p'(t)
 &=p(t)^2-a_1(t)p(t)
   +a_2(t)\frac{u(\tau(t))}{u(t)}
   \label{eq:Riccati-identity}\\
 &\ge
 \left(p(t)-\frac{a_1(t)}2\right)^2
 +a_2(t)-\frac{a_1(t)^2}{4}.
 \notag
\end{align}
The strict inequality \(k>\mu^2/4\) supplies
\(\varepsilon>0\) such that the last two terms are at least
\(\varepsilon\) for all sufficiently large \(t\).  Hence
\(p'\ge\varepsilon\) there.  Once \(p\) exceeds twice an eventual bound
for \(|a_1|\), identity \eqref{eq:Riccati-identity} and
\(a_2u(\tau)/u>0\) give
\[
 p'(t)\ge p(t)^2-|a_1(t)|p(t)\ge\frac12p(t)^2.
\]
Choose \(t_0\) after this has occurred.  As long as \(p\) remains finite,
\[
 \left(\frac1{p(t)}\right)'
 =-\frac{p'(t)}{p(t)^2}\le-\frac12,
 \qquad
 \frac1{p(t)}
 \le\frac1{p(t_0)}-\frac{t-t_0}{2}.
\]
The right-hand side vanishes at
\(t=t_0+2/p(t_0)\), so \(p\) must blow up no later than that time.  This
contradicts the positivity and \(C^2\)-regularity of \(u\) on
\([T_0,\infty)\).
\end{proof}

To apply the comparison result we need convergence to the equilibrium
and enough regularity to differentiate the rate equation.  The second
requirement makes it important to deal with reflection first.  For
example, persistent input above capacity can fill the queue.  If it
does, the maximum reported waiting time forces the rate back down.
If it does not, the bounded increase in waiting time controls the
integral of the excess rate.  The next lemma treats both signs.

\begin{lemma}[Convergence on a one-sign tail]\label{lem:one-sign-tail}
Let \((v,w)\) be a solution of the centered system
\eqref{eq:v-equation}, \eqref{eq:w-equation}.
\begin{enumerate}[label=\textup{(\roman*)}]
	\item If \(v(t)>0\) and \(v(\eta(t))\ge0\) for every \(t\ge T_0\), then
	\[
	v(t)\longrightarrow0,\qquad w(t)\longrightarrow0
	\quad\text{as }t\to\infty.
	\]
	Moreover, \(w(t)\in\operatorname{int}J\) for all sufficiently large
	\(t\).
	\item If \(v(t)<0\) and \(v(\eta(t))\le0\) for every \(t\ge T_0\), then
	the same conclusions hold.
\end{enumerate}
\end{lemma}

\begin{proof}
We give both sign cases, including the boundary alternatives.  In case
\textup{(i)}, \(w\) is nondecreasing.  If it reaches the upper boundary
\(q/c-z_*\), the delayed rate is nonnegative and the reflected equation
makes \(w\) remain there.  Since \(f(v)\ge0\) for \(v>0\),
\[
 \dot v(t)=-f(v(t))-g(q/c-z_*)
 \le-g(q/c-z_*)<0.
\]
This forces \(v\) to reach zero in finite time, contrary to the
hypothesis.  Thus the upper boundary is never reached and
\(w(t)\uparrow\ell\) as \(t\to\infty\) for some \(\ell\in J\).

By \eqref{eq:eta-slopes}, \(\eta(t)\to\infty\) as \(t\to\infty\).
Choose \(T\ge T_0\) so
that \(\eta(T)\ge T_0\).  Then \(v(\eta(t))>0\) for every \(t\ge T\).
If the trajectory is at the lower boundary, this strict delayed sign makes
it enter the interior of \(J\); after increasing \(T\), if necessary, the
interior identity \(\dot w=h(v\circ\eta)\) holds for all \(t\ge T\).
Since \(\eta\) is
absolutely continuous and \(\eta'(t)\le c/a\) almost everywhere, the
change of variables \(s=\eta(t)\), together with
\(h(\xi)=\xi/(c+\xi)\ge\xi/b\) for \(\xi\ge0\), yields
\begin{align}
 \int_{\eta(T)}^\infty v(s)\,ds
 &=\int_T^\infty v(\eta(t))\eta'(t)\,dt \notag\\
 &\le\frac ca\int_T^\infty v(\eta(t))\,dt
 \le\frac{bc}{a}\int_T^\infty h(v(\eta(t)))\,dt \notag\\
 &=\frac{bc}{a}\bigl(\ell-w(T)\bigr)<\infty.
 \label{eq:positive-tail-integral}
\end{align}
The rate equation and boundedness of \(v,w\) show that \(\dot v\) is
bounded; hence \(v\) is uniformly continuous.  Barbalat's lemma
\cite[Lemma~8.2]{Khalil2002}, applied to
\eqref{eq:positive-tail-integral}, gives \(v(t)\to0\) as
\(t\to\infty\).  The rate equation then gives
\[
 \dot v(t)\longrightarrow-g(\ell)
 \quad\text{as }t\to\infty.
\]
If this limit were nonzero, \(v\) could not converge to zero: for all
large \(t\), its derivative would have a fixed sign and magnitude bounded
away from zero.  Thus \(g(\ell)=0\), and strict monotonicity of \(g\)
implies \(\ell=0\).  Since \(0\) is an interior point of \(J\), one has
\(w(t)\in\operatorname{int}J\) for all sufficiently large \(t\).

For case \textup{(ii)}, put \(U=-v>0\).  Now \(w\) is nonincreasing.  If
it reaches the lower boundary \(-z_*\), reflection keeps it there, and
\(f(v)\le0\) gives
\[
 \dot v(t)=-f(v(t))-g(-z_*)\ge-g(-z_*)>0,
\]
again forcing a zero in finite time.  Hence \(w(t)\downarrow\ell\) as
\(t\to\infty\).
After choosing \(T\) so that \(\eta(T)\ge T_0\), one has
\(v(\eta(t))<0\) for every \(t\ge T\).  Hence a possible upper-boundary
segment has ended and the trajectory has entered the interior of \(J\).
There
\[
 -\dot w(t)=-h(-U(\eta(t)))
 =\frac{U(\eta(t))}{c-U(\eta(t))}
 \ge\frac1cU(\eta(t)).
\]
The same change of variables gives the explicit estimate
\begin{align}
 \int_{\eta(T)}^\infty U(s)\,ds
 &\le\frac ca\int_T^\infty U(\eta(t))\,dt \notag\\
 &\le\frac{c^2}{a}\int_T^\infty[-h(-U(\eta(t)))]\,dt
 =\frac{c^2}{a}\bigl(w(T)-\ell\bigr)<\infty.
 \label{eq:negative-tail-integral}
\end{align}
Since \(U'\) is bounded, Barbalat's lemma
\cite[Lemma~8.2]{Khalil2002} gives \(U(t)\to0\) as \(t\to\infty\).  From
\[
 U'(t)=f(-U(t))+g(w(t))
\]
we obtain \(U'(t)\to g(\ell)\) as \(t\to\infty\); convergence of \(U\)
forces this limit to be zero, so \(\ell=0\).  Eventual membership in
\(\operatorname{int}J\) follows as above.
\end{proof}

On a positive arc the distance of the rate from capacity is \(v\).
On a negative arc it is \(-v\).  In either case the equation for
this distance has the form required by Lemma~\ref{lem:Riccati} once
the queue is in the interior, and the coefficient of the delayed term
tends to the same gain \(\nu/c\).

\begin{proposition}[Pointwise existence of two crossings]
\label{prop:pointwise-crossings}
Assume \ref{H1}, \ref{H2}, \(\mu>0\), and
\begin{equation}\label{eq:high-gain}
 \frac{\nu}{c}>\frac{\mu^2}{4}.
\end{equation}
Then, for every \(u\in\cD\setminus\{e_r\}\), the two zeros in
\eqref{eq:first-two-zeros} are finite.
\end{proposition}

\begin{proof}
Suppose first that \(t_1(u)=\infty\).  Then \(v(t)>0\) for \(t>0\).
The initial histories in \(\cD\) are nonnegative, so all delayed rate
values are nonnegative as well.  Lemma~\ref{lem:one-sign-tail}\textup{(i)}
therefore gives \(v(t)\to0\) and \(w(t)\to0\) as \(t\to\infty\), together
with eventual membership of \(w(t)\) in \(\operatorname{int}J\).

Choose \(S_0>0\) so large that \(w(t)\in\operatorname{int}J\) for
\(t\ge S_0\).  On \([S_0,\infty)\), the map
\(t\mapsto v(\eta(t))\) is continuous, so
\(\dot w=h(v\circ\eta)\) is continuous and \(w\in C^1\).  Equation
\eqref{eq:v-equation} and \ref{H1} then give
\(v\in C^2([S_0,\infty))\), and differentiation holds classically:
\begin{equation}\label{eq:positive-tail}
 v''(t)+f'(v(t))v'(t)
 +\frac{g'(w(t))}{c+v(\eta(t))}v(\eta(t))=0.
\end{equation}
Here \(\eta(t)\le t-1<t\), while \eqref{eq:eta-slopes} gives
\(\eta(t)\to\infty\) as \(t\to\infty\).  Choose \(S_1>S_0\) so large that
\(\eta(t)\ge S_0\) for every \(t\ge S_1\).  Moreover, continuity of
\(f'\) and \(g'\), together with
\(v(t),w(t),v(\eta(t))\to0\) as \(t\to\infty\), gives
\[
 a_1(t)=f'(v(t))\to\mu,\qquad
 a_2(t)=\frac{g'(w(t))}{c+v(\eta(t))}
 \to\frac{\nu}{c}
 \quad\text{as }t\to\infty.
\]
Thus every hypothesis of Lemma~\ref{lem:Riccati}, with
\(T_0=S_0\), \(T_1=S_1\), \(u=v\), and \(\tau=\eta\), is satisfied.
That lemma and \eqref{eq:high-gain} give a contradiction.  Hence
\(t_1(u)<\infty\).

The first-crossing part of the proof of
Proposition~\ref{prop:sign-propagation} gives
\(w(t_1)>0\), \(\dot v(t_1)<0\), and hence \(v(t)<0\) immediately
after \(t_1\); that part does not use existence of \(t_2\).
If \(t_2(u)=\infty\), then for \(t\ge t_1^*\) all delayed
rate values are nonpositive and \(v(t)<0\).
Lemma~\ref{lem:one-sign-tail}\textup{(ii)} gives
\(v(t)\to0\), \(w(t)\to0\) as \(t\to\infty\), and eventual membership
of \(w(t)\) in \(\operatorname{int}J\).  Writing
\(U=-v>0\), choose \(S_0>t_1^*\) so large that
\(w(t)\in\operatorname{int}J\) on \([S_0,\infty)\).  The same regularity argument gives
\(U\in C^2([S_0,\infty))\) and the classical identity
\[
 U''(t)+f'(-U(t))U'(t)
 +\frac{g'(w(t))}{c-U(\eta(t))}U(\eta(t))=0.
\]
Again \(\eta(t)<t\) and \(\eta(t)\to\infty\) as \(t\to\infty\).  Choose \(S_1>S_0\) so
that \(\eta(t)\ge S_0\) for every \(t\ge S_1\).  Then
\[
 f'(-U(t))\longrightarrow\mu,\qquad
 \frac{g'(w(t))}{c-U(\eta(t))}\longrightarrow\frac{\nu}{c}.
\]
Both limits are taken as \(t\to\infty\).
All hypotheses of Lemma~\ref{lem:Riccati}, with \(T_0=S_0\),
\(T_1=S_1\), \(u=U\), and \(\tau=\eta\), are satisfied, contradicting
\eqref{eq:high-gain}.  Hence \(t_2(u)<\infty\).
\end{proof}

We have now established the existence of two crossings for each
nontrivial initial state.  Away from \(e_r\), continuity of the
second crossing time gives a uniform bound on every compact subset
of the section.  The difficulty at \(e_r\) is that the limiting
rate is identically equal to capacity.  Passing directly to the
limit would therefore erase the signs that locate the crossings.

To retain those signs, we adapt the rescaling used in the proof of
ejectivity.  This time we divide by the distance of the initial state
from \(e_r\) and need estimates only on fixed finite intervals.
The growing oscillatory component of the limiting linear solution
allows us to choose three successive times at which the centered rate
has alternating signs.  Uniform convergence then forces two crossings
in the approximating nonlinear solutions.

\begin{lemma}[Uniform crossings near the equilibrium]
\label{lem:local-crossings}
Assume the hypotheses of Proposition~\ref{prop:pointwise-crossings} and
\[
 k_0<\frac{\nu}{c}<k_1.
\]
There exist \(\varepsilon_*>0\) and \(T_{\mathrm{loc}}>0\) such that
\[
 0<\norm{u-e_r}<\varepsilon_*
 \quad\Longrightarrow\quad
 t_2(u)\le T_{\mathrm{loc}}
\]
for \(u\in\cD\).
\end{lemma}

\begin{proof}
Suppose otherwise.  By Proposition~\ref{prop:pointwise-crossings}, for
each \(n\) there is \(u_n=(\phi_n,\zeta_n)\in\cD\) such that
\[
 0<a_n:=\norm{u_n-e_r}<\frac1n,
 \qquad t_2(u_n)>n.
\]
Define
\[
 \xi_n=\frac{\mathfrak r(u_n)-\mathfrak r(e_r)}{a_n}.
\]
For \(u_n\in\cD\), the full history vanishes on
\([-r,-\zeta_n-1]\), where \(-\zeta_n-1\ge-r_*\).  Thus its supremum norm
on \([-r,0]\) equals that on \([-r_*,0]\).  Since \(\phi_n\ge0\) is
nondecreasing and \(\zeta_n\le z_*\),
\[
 a_n=\phi_n(0)+z_*-\zeta_n=m(Ru_n).
\]
It follows directly from the product norms that
\(\norm{\xi_n}_*=1\).  If \(Ru_n=(\psi_n,\zeta_n)\), then the stretching
formula \eqref{eq:Q} and \eqref{eq:V} give
\[
 \lip\!\left(\frac{\phi_n}{a_n}\right)
 =\frac{\lip(\psi_n)}{a_n(\zeta_n+1)}
 \le\frac{\lip(\psi_n)}{a_n}
 \le L_1.
\]
The tangent-cone conditions are also preserved under this normalization.
Consequently, Arzel\`a--Ascoli gives, after passage to a subsequence,
\[
 \xi_n\longrightarrow\xi\in\Sigma_{L_1}
 \quad\text{as }n\to\infty.
\]
In particular, Corollary~\ref{cor:uniform-unstable} yields
\begin{equation}\label{eq:local-unstable-lower}
 \norm{\pi_u\xi}_*\ge d_u>0.
\end{equation}

Fix \(T>0\).  The quantitative estimate
\eqref{eq:semiflow-Lipschitz}, with
\(C_T=M e^{(1+L)T}\), gives
\begin{equation}\label{eq:local-semiflow-bound}
 \sup_{0\le t\le T}
 \norm{\Theta(t,u_n)-\Theta(t,e_r)}
 \le C_Ta_n.
\end{equation}
Put \(d_*=\min\{z_*,q/c-z_*\}>0\).  For all sufficiently large \(n\),
\(C_Ta_n<d_*\), so \eqref{eq:local-semiflow-bound} excludes reflection
on this fixed interval \([0,T]\).  This conclusion is asserted only for
fixed \(T\); below we diagonalize over \(T=1,2,\ldots\).

Normalize the centered solutions by
\[
 V_n(t)=\frac{v^{u_n}(t)}{a_n},
 \qquad
 W_n(t)=\frac{w^{u_n}(t)}{a_n}.
\]
On \([0,T]\) they satisfy the integral equations
\begin{align}
 V_n(t)
 &=V_n(0)-\int_0^t
 \left[
 \frac{f(a_nV_n(s))}{a_n}
 +
 \frac{g(a_nW_n(s))}{a_n}\right]\,ds,
 \label{eq:local-normalized-V}\\
 W_n(t)
 &=W_n(0)+\int_0^t
 \frac{h\!\left(a_nV_n(s-r_*-a_nW_n(s))\right)}{a_n}\,ds.
 \label{eq:local-normalized-W}
\end{align}
The normalized initial histories are defined on the full interval
\([-r,0]\); by construction they vanish on \([-r,-r_*]\), and the
zero extension preserves the Lipschitz bound proved above.  Estimate
\eqref{eq:local-semiflow-bound} therefore bounds \(V_n\) uniformly on
\([-r,T]\) and \(W_n\) uniformly on \([0,T]\).  The initial Lipschitz
bound and the differential equations give a constant \(C'_T\), independent
of \(n\), such that
\[
 \lip(V_n|_{[-r,T]})+\lip(W_n|_{[0,T]})\le C'_T.
\]
Thus these functions are equibounded and equicontinuous.

For completeness, we record the passage to the linear limit.  On every
fixed interval the uniform Taylor remainders
\begin{align*}
 \rho^f_n(s)&=\frac{f(a_nV_n(s))}{a_n}-\mu V_n(s),\\
 \rho^g_n(s)&=\frac{g(a_nW_n(s))}{a_n}-\nu W_n(s),\\
 \rho^h_n(s)&=\frac{h(a_nV_n(s))}{a_n}-\frac1cV_n(s)
\end{align*}
satisfy
\[
 \norm{\rho^f_n}_{[0,T]}+
 \norm{\rho^g_n}_{[0,T]}+
 \norm{\rho^h_n}_{[-r,T]}\longrightarrow0
 \quad\text{as }n\to\infty.
\]
For \(0\le s\le T\), the moving point is
\(\eta_n(s)=s-z^{u_n}(s)-1\in[-r,T]\).  Therefore
\begin{align*}
 &\left|V_n(s-r_*-a_nW_n(s))-V_n(s-r_*)\right|\\
 &\hspace{35mm}\le
 C'_T a_n|W_n(s)|\longrightarrow0
 \quad\text{as }n\to\infty
\end{align*}
uniformly for \(0\le s\le T\).  Hence the moving delay causes no
additional remainder.

Apply Arzel\`a--Ascoli first on \([-r,1]\), then on
\([-r,2]\), and so on.  As \(n\to\infty\), a diagonal subsequence
converges to functions \(V,W\) uniformly on compact intervals of their respective
domains.  The restriction of the limiting rate to \([-r_*,0]\),
together with \(W(0)\), is the initial state \(\xi\).
Passing to the limit in
\eqref{eq:local-normalized-V}--\eqref{eq:local-normalized-W} gives
\begin{align*}
 V(t)&=V(0)-\int_0^t[\mu V(s)+\nu W(s)]\,ds,\\
 W(t)&=W(0)+\frac1c\int_0^t V(s-r_*)\,ds.
\end{align*}
Thus
\[
 (V_t,W(t))=\mathcal T(t)\xi
 \qquad(t\ge0).
\]

Decompose \(\xi=\xi_u+\xi_s\), where \(\xi_u\in E^u\) and
\(\xi_s\in E^s\), according to \eqref{eq:spectral-splitting}.  By
\eqref{eq:local-unstable-lower}, \(\xi_u=\pi_u\xi\ne0\).  The first
component of \(\mathcal T(t)\xi_u\) cannot vanish identically: if it did,
the first equation of \eqref{eq:linearized-system} would imply
\(W_u\equiv0\), and hence \(\xi_u=0\).  The rotation formula
following \eqref{eq:dichotomy} therefore gives constants \(A,B\),
not both zero, for the rate component.  The stable estimate in \eqref{eq:dichotomy}
then yields
\begin{equation}\label{eq:linear-sinusoidal-dominance}
 V(t)=e^{\alpha t}
 \bigl(A\cos(\beta t)+B\sin(\beta t)\bigr)
 +O(e^{-\sigma t}).
\end{equation}
Here \((A,B)\ne(0,0)\), and the implicit constant in the remainder
depends only on the fixed limiting initial state \(\xi\).
Write
\[
 A\cos(\beta t)+B\sin(\beta t)
 =R\cos(\beta t-\theta),
 \qquad R=\sqrt{A^2+B^2}>0.
\]
Choose an integer \(N\) so large that the stable remainder in
\eqref{eq:linear-sinusoidal-dominance} has magnitude less than
\(\tfrac12Re^{\alpha t}\) at the three times
\[
 s_j=\frac{\theta+2\pi N+(j-1)\pi}{\beta},
 \qquad j=1,2,3,
\]
and so that \(s_1>0\).  Then
\[
 V(s_1)>0,\qquad V(s_2)<0,\qquad V(s_3)>0.
\]
Uniform convergence on \([0,s_3]\) transfers these strict signs to
\(V_n\) for all large \(n\).  The intermediate value theorem supplies
one zero in each of \((s_1,s_2)\) and \((s_2,s_3)\).  Since
\(v^{u_n}=a_nV_n\), its second positive-time zero satisfies
\(t_2(u_n)<s_3\).  This contradicts \(t_2(u_n)>n\) once \(n>s_3\).
\end{proof}

The gain inequality \eqref{eq:high-gain} rules out an
approach to capacity from one side, while the spectral condition
\eqref{eq:E-spectral} supplies the unstable pair used to bound
crossing times near equilibrium.  When both conditions hold, we can
combine the local bound just obtained with the bound on the remaining
compact part of the section.

\begin{theorem}[Verification of (R)]\label{thm:return-verification}
Assume \ref{H1}, \ref{H2}, \(\mu>0\), and
\begin{equation}\label{eq:return-parameter-region}
 \max\left\{k_0,\frac{\mu^2}{4}\right\}
 <\frac{\nu}{c}<k_1.
\end{equation}
Then the return hypothesis (R) holds.
\end{theorem}

\begin{proof}
Proposition~\ref{prop:pointwise-crossings} gives two crossings for every
non-equilibrium state, and Lemma~\ref{lem:local-crossings} bounds their
second crossing by \(T_{\mathrm{loc}}\) whenever
\(0<\norm{u-e_r}<\varepsilon_*\).  Decrease \(\varepsilon_*\), if
necessary, so that the closed annulus
\[
 \cA_*=
 \left\{u\in\cD:
 \norm{u-e_r}\ge\frac{\varepsilon_*}{2}\right\}
\]
is nonempty and compact and contains no equilibrium.  On \(\cA_*\),
Lemma~\ref{lem:crossings} shows that \(u\mapsto t_2(u)\) is continuous,
so it has a finite maximum \(T_{\mathrm{ann}}\).  Every
\(u\ne e_r\) belongs either to the local neighborhood
\(\{\norm{u-e_r}<\varepsilon_*\}\) or to \(\cA_*\).  Therefore
\[
 T_0=\max\{T_{\mathrm{loc}},T_{\mathrm{ann}}\}
\]
is the constant required in (R).
\end{proof}

Substituting \eqref{eq:return-parameter-region} for the return
hypothesis in Theorem~\ref{thm:existence} gives the main result.
All its conditions can be checked from the queue parameters and the
feedback functions.

\begin{theorem}[Unconditional periodic orbit]\label{thm:unconditional}
Assume that there exists \(z_*\in(0,q/c)\) satisfying
\(\widetilde f(c)=\widetilde g(z_*)\), and assume
\ref{W1}--\ref{W3} with \(K=K_1\), \ref{H1}, \ref{H2}, \(\mu>0\), and
\eqref{eq:return-parameter-region}.  Then
\eqref{eq:x}--\eqref{eq:z} has a nonconstant slowly oscillating periodic
solution about the capacity equilibrium
\((c,cz_*,z_*)\).
\end{theorem}

\begin{proof}
Theorem~\ref{thm:return-verification} supplies (R), and
Theorem~\ref{thm:existence} applies.
\end{proof}

\subsection{A nonempty affine parameter region}

The gain must be large enough to force crossings while the rate law
must point into the allowed rate interval at both endpoints.  We show
that these requirements are compatible.  Affine feedback makes the
two endpoint tests explicit and leaves the implicit queueing delay
unchanged.  Consider the family
\begin{equation}\label{eq:affine-family}
 \widetilde f(x)=F_0-\mu(x-c),
 \qquad
 \widetilde g(z)=F_0+\nu(z-z_*),
\end{equation}
where \(F_0\in\R\), \(\mu>0\), and \(\nu>0\).  Then
\[
 f(v)=\mu v,
 \qquad
 g(w)=\nu w,
\]
so \ref{H1} holds.  Hypothesis \ref{H2}, and equivalently the strict
inward-pointing condition at the rate boundaries, follows from
\begin{equation}\label{eq:affine-inward}
 \nu\left(\frac qc-z_*\right)<\mu(c-a),
 \qquad
 \nu z_*<\mu(b-c).
\end{equation}
The spectral condition is the explicit open inequality
\begin{equation}\label{eq:affine-spectral}
 k_0<\frac\nu c<k_1,
\end{equation}
where \(k_0,k_1\) are determined by
\eqref{eq:omega-n}--\eqref{eq:k-n}.

The following example places the equilibrium queue halfway between
the two reflecting boundaries.  Take
\begin{equation}\label{eq:parameter-example}
 c=1,
 \qquad
 a=\frac15,
 \qquad
 b=3,
 \qquad
 q=\frac25,
 \qquad
 z_*=\frac15,
 \qquad
 \mu=\nu=1.
\end{equation}
Then \(r_*=6/5\), and \eqref{eq:affine-inward} reads
\(1/5<4/5\) and \(1/5<2\).  The first frequency is the unique solution of
\[
 \frac65\omega_0=\arctan(1/\omega_0),
\]
and, for
\[
 F(\omega)=\frac65\omega-\arctan(1/\omega),
\]
direct evaluation gives
\[
 F(0.75)=-0.027295\ldots<0,
 \qquad
 F(0.78)=0.027630\ldots>0.
\]
Thus \(0.75<\omega_0<0.78\).  Consequently,
\[
 \omega_0=0.7648711715\ldots,
 \qquad
 k_0=\omega_0\sqrt{\omega_0^2+1}
 =0.9629566778\ldots<1,
\]
whereas \(\omega_1>2\pi/r_*>5\) gives \(k_1>1\).  Thus
\eqref{eq:affine-spectral} holds.  Taking, for instance, \(F_0=2\)
produces explicit functions on \([a,b]\) and \([0,q/c]\) satisfying all
equilibrium, regularity, inward-pointing, and spectral assumptions.  In
addition,
\[
 \frac{\nu}{c}=1>\frac14=\frac{\mu^2}{4}.
\]
Thus \eqref{eq:return-parameter-region} holds, and
Theorem~\ref{thm:unconditional} proves that this concrete queueing-delay
system has a nonconstant slowly oscillating periodic solution.

More generally, the affine parameter region
\begin{equation}\label{eq:affine-open-region}
 \begin{gathered}
 0<a<c<b,\qquad 0<z_*<q/c,\qquad \mu,\nu>0,\\
 \nu(q/c-z_*)<\mu(c-a),\qquad
 \nu z_*<\mu(b-c),\\
 \max\{k_0,\mu^2/4\}<\nu/c<k_1
 \end{gathered}
\end{equation}
is open and nonempty, as \eqref{eq:parameter-example} demonstrates.

The example also gives information about nonlinear feedback laws.
The strict inequalities leave room to perturb the two functions while
keeping the same capacity and equilibrium waiting time.  The conclusion
concerns existence for each perturbed system.  It does not require
following a particular periodic orbit as the feedback varies.

\begin{corollary}[\(C^2\)-robustness near the affine family]
\label{cor:C2-robustness}
Fix \(a,b,c,q,z_*\) and affine functions
\((\widetilde f_0,\widetilde g_0)\) of the form
\eqref{eq:affine-family} whose parameters satisfy
\eqref{eq:affine-open-region}.  There exists \(\delta>0\) with the
following property.  If \(\widehat f,\widehat g\) are \(C^2\) functions
on fixed open neighborhoods of \([a,b]\) and \([0,q/c]\), respectively,
such that
\begin{equation}\label{eq:C2-neighborhood}
 \norm{\widehat f-\widetilde f_0}_{C^2([a,b])}
 +\norm{\widehat g-\widetilde g_0}_{C^2([0,q/c])}<\delta
\end{equation}
and satisfy the equilibrium normalization
\[
 \widehat f(c)=\widehat g(z_*),
\]
then the system with feedbacks \(\widehat f,\widehat g\) has a
nonconstant slowly oscillating periodic solution about
\((c,cz_*,z_*)\).
\end{corollary}

\begin{proof}
Here
\[
 \norm{F}_{C^2(I)}
 =\max_{0\le j\le2}\sup_{\xi\in I}|F^{(j)}(\xi)|.
\]
Recenter the perturbed functions by
\[
 \widehat f_c(v)=\widehat f(c)-\widehat f(c+v),
 \qquad
 \widehat g_c(w)=\widehat g(z_*+w)-\widehat g(z_*).
\]
The imposed normalization gives
\(\widehat f_c(0)=\widehat g_c(0)=0\) at the same interior equilibrium.
For the affine pair, the derivatives of the centered functions are the
positive constants \(\mu,\nu\), and both inequalities in
\eqref{eq:affine-inward} have positive margins.  Consequently, sufficiently
small \(C^2\) perturbations preserve the monotonicity in \ref{H1}, the
inward-pointing inequalities \ref{H2}, and \ref{W3}.

Set
\[
 \widehat\mu=-\widehat f'(c),
 \qquad
 \widehat\nu=\widehat g'(z_*).
\]
Because \(z_*\) is fixed in this perturbation class, the equilibrium delay
\(r_*=1+z_*\) is fixed as well.
The frequencies defined by \eqref{eq:omega-n} and hence the thresholds
\(k_0(\widehat\mu),k_1(\widehat\mu)\) depend continuously on
\(\widehat\mu>0\), by the implicit-function theorem.  Since all
inequalities in \eqref{eq:affine-open-region} are strict, reducing
\(\delta\) preserves
\[
 \max\left\{k_0(\widehat\mu),
 \frac{\widehat\mu^2}{4}\right\}
 <\frac{\widehat\nu}{c}
 <k_1(\widehat\mu).
\]
Finally, recompute \(K_0,K_1,L_0,L_1\) from
\eqref{eq:K0K1}--\eqref{eq:L0L1} for the perturbed feedbacks.
Then \ref{W2} holds with \(K=K_1\), and all hypotheses of
Theorem~\ref{thm:unconditional} are satisfied.  That theorem proves the
claim.
\end{proof}

\subsection*{AI declaration}
During the preparation of this work, the author used ChatGPT to elaborate technical details and improve the language. After using this tool/service, the author reviewed and edited the content as needed and take full responsibility for the content of the published article.

\subsection*{Acknowledgement}
This research was supported by the National Research, Development and Innovation Office, Hungary, grant no. 2024-1.2.3-HU-RIZONT-2024-00034.

\bibliographystyle{plain}
\bibliography{slowly_oscillating_queueing_delay}

\end{document}